\documentclass[11pt]{article}

\usepackage[utf8]{inputenc}
\usepackage[T1]{fontenc}
\usepackage{iftex}

\usepackage[margin=1in]{geometry}
\usepackage{charter}
\usepackage[square,comma,sort&compress]{natbib}
\usepackage{tabularx}

\usepackage{url}
\usepackage{booktabs}
\usepackage{amsfonts}
\ifPDFTeX
  \ifnum\pdfoutput>0
    \usepackage[protrusion=true,expansion=true,tracking=true]{microtype}
  \else
    \usepackage[protrusion=true,expansion=false,tracking=true]{microtype}
  \fi
\else
\ifXeTeX
    \usepackage[protrusion=true,expansion=false]{microtype}\else
    \usepackage[protrusion=true,expansion=true,tracking=true]{microtype}\fi
\fi
\usepackage{nicefrac}
\usepackage{xspace}
\usepackage{bm}
\usepackage{amsmath}
\usepackage{amsthm}
\usepackage{amssymb}
\usepackage{mathtools}
\usepackage{tikz}
\usetikzlibrary{calc,decorations.pathreplacing}
\usepackage{xparse}
\usepackage{enumitem}
\usepackage{xcolor}
\usepackage{aliascnt}
\usepackage{hyperref}
\usepackage[capitalize,nameinlink,noabbrev]{cleveref}

\definecolor{darkblue}{rgb}{0.0,0.0,0.45}
\definecolor{slate}{RGB}{62,92,130}\hypersetup{
  colorlinks=true,
  linkcolor=darkblue,
  citecolor=darkblue,
  urlcolor=darkblue
}

\theoremstyle{plain}
\numberwithin{equation}{section}
\newtheorem{theorem}{Theorem}[section]
\numberwithin{theorem}{section}
\newaliascnt{lemma}{theorem}
\newtheorem{lemma}[lemma]{Lemma}
\aliascntresetthe{lemma}
\newaliascnt{proposition}{theorem}
\newtheorem{proposition}[proposition]{Proposition}
\aliascntresetthe{proposition}
\newaliascnt{corollary}{theorem}
\newtheorem{corollary}[corollary]{Corollary}
\aliascntresetthe{corollary}
\newcommand{\restatedname}{}
\newtheorem*{restatedthm}{\restatedname}
\newenvironment{restated}[1]{\renewcommand{\restatedname}{\Cref*{#1}}\restatedthm}{\endrestatedthm}
\theoremstyle{definition}
\newaliascnt{definition}{theorem}
\newtheorem{definition}[definition]{Definition}
\aliascntresetthe{definition}
\newaliascnt{remark}{theorem}
\newtheorem{remark}[remark]{Remark}
\aliascntresetthe{remark}

\DeclareMathOperator{\conv}{conv}
\newcommand{\R}{\mathbb R}
\newcommand{\ST}{\operatorname{ST}}
\newcommand{\xc}{\operatorname{xc}}
\newcommand{\Trees}{\mathcal T}
\newcommand{\A}{\mathcal A}
\newcommand{\supp}{\operatorname{supp}}
\newcommand{\defeq}{\mathrel{\mathop:}=}
\DeclareRobustCommand{\leanverified}{\mbox{\normalfont\footnotesize\hyperref[sec:verification]{[\textsc{Lean}]}}}
\DeclareRobustCommand{\leanverifiedfor}[1]{\mbox{\normalfont\footnotesize\hyperref[sec:verification]{[\textsc{Lean}, #1]}}}
\graphicspath{{images/}}

\makeatletter
\AtBeginDocument{\@ifpackageloaded{cleveref}{\crefname{theorem}{Theorem}{Theorems}
    \Crefname{theorem}{Theorem}{Theorems}
    \crefname{lemma}{Lemma}{Lemmas}
    \Crefname{lemma}{Lemma}{Lemmas}
    \crefname{proposition}{Proposition}{Propositions}
    \Crefname{proposition}{Proposition}{Propositions}
    \crefname{corollary}{Corollary}{Corollaries}
    \Crefname{corollary}{Corollary}{Corollaries}
    \crefname{definition}{Definition}{Definitions}
    \Crefname{definition}{Definition}{Definitions}
    \crefname{remark}{Remark}{Remarks}
    \Crefname{remark}{Remark}{Remarks}
  }{}}
\makeatother

\newcommand{\cB}{\mathcal B}
\newcommand{\cG}{\mathcal G}
\newcommand{\cP}{\mathcal P}
\newcommand{\cQ}{\mathcal Q}
\newcommand{\cS}{\mathcal S}
\newcommand{\Prob}{\mathbb P}
\newcommand{\Exp}{\mathbb E}
\newcommand{\Capt}{\mathsf{Cap}}
\newcommand{\rankp}{\operatorname{rank}_+}
\newcommand{\lP}{\mathsf P}
\newcommand{\lS}{\mathsf S}
\newcommand{\lQ}{\mathsf Q}
\newcommand{\cR}{\mathcal R}
\newcommand{\cJ}{\mathcal J}
\newcommand{\cL}{\mathcal L}
\newcommand{\PiO}{\Pi_p}
\newcommand{\PiT}{\Pi^{\scriptscriptstyle(2)}_p}
\newcommand{\CaptT}{\mathsf{Cap}^{\scriptscriptstyle(2)}}
\newcommand{\Bin}{\operatorname{Bin}}
\newcommand{\eqdef}{\mathrel{=\mathop:}}
\providecommand{\ind}{\mathbf 1}
\tikzset{
  vtx/.style={circle,fill=black,inner sep=1.3pt},
  hub/.style={circle,draw=black,fill=white,thick,inner sep=1.7pt},
  spine/.style={very thick},
  rowS/.style={rounded corners=9pt,fill=darkblue!7,draw=darkblue!70,dashed},
  zero/.style={rounded corners=7pt,fill=red!9,draw=red!60!black},
  forbidden/.style={red!65!black,dashed,thick},
}
\newcommand{\smallbroom}{\node[hub,label={[font=\scriptsize]above:$t$}] (t) at (0,1) {};
  \node[hub,label={[font=\scriptsize,label distance=-1pt]below right:$a$}] (a) at (-1.1,0) {};
  \node[hub,label={[font=\scriptsize,label distance=-1pt]below left:$b$}] (b) at (1.1,0) {};
  \draw[spine] (a) -- (t) -- (b);
  \foreach \i/\x/\y in {1/-1.95/0.6, 2/-2.1/-0.2, 3/-1.75/-0.9}
    {\node[vtx] (p\i) at (\x,\y) {}; \draw (a) -- (p\i);}
  \foreach \i/\x/\y in {1/1.95/0.6, 2/2.1/-0.2, 3/1.75/-0.9}
    {\node[vtx] (q\i) at (\x,\y) {}; \draw (b) -- (q\i);}
}

\title{A Near-Cubic Lower Bound on the Extension \\ Complexity of the Spanning Tree Polytope}

\author{Nico Pelleriti\\
Zuse Institute Berlin, Germany and\\
Institute of Mathematics, Technische Universit\"at Berlin\\
\texttt{pelleriti@zib.de}\\
\and
Sebastian Pokutta\\
Zuse Institute Berlin, Germany and\\
Institute of Mathematics, Technische Universit\"at Berlin\\
\texttt{pokutta@zib.de}}
\date{December 9, 2026; revised December 14, 2026}

\begin{document}
\maketitle

\begin{abstract}
Every extended formulation of the spanning tree polytope of the complete graph $K_n$ has
$\Omega(n^3/\log^7n)$ inequalities, without any symmetry assumption. This matches the
$O(n^3)$ formulations of Wong and Martin up to a polylogarithmic factor. The bound holds
already for the nonnegative rank of the slack matrix of the subtour inequalities of a single
size $s$, for any $n/16\le s\le n/8$. Support-based covering bounds cannot give such a lower
bound: by a separate double-broom argument, we show that the subtour slack matrix with all row
sizes has rectangle covering number, and even fractional rectangle covering number,
$\Theta(n^2\log n)$. Our proof uses the values of the slack matrix. Given a nonnegative
factorization, we choose a single spanning
tree and compare, term by term, rows that omit one vertex with rows that omit two adjacent
vertices. The exact slacks of these rows have a surplus that no factorization with few terms
can reproduce. Through clique minors, the bound transfers to sparse graphs, giving
$\Omega(N^{3/2}/\log^7N)$ for explicit subcubic graphs on $N$ vertices with strongly
sublinear separators. The near-cubic and the double-broom lower bounds for $K_n$ are formalized in
Lean~4.
\end{abstract}

\section{Introduction}
The spanning tree polytope is one of the most well-known and studied objects in
polyhedral combinatorics. For the complete graph $K_n$, let
\[
  P_{\ST}(K_n)=\conv\{\chi^T\in\{0,1\}^{E(K_n)}:T\text{ is a spanning tree of }K_n\}.
\]
\citet{Edmonds1970} gave the standard complete linear description of this polytope:
the equation $x(E(K_n))=n-1$, the nonnegativity constraints, and the subtour
inequalities $x(E(S))\le |S|-1$ for nonempty proper subsets $S\subset[n]$. This description
has exponentially many inequalities, and \citet{Martin1991} gave an extended formulation of
size $O(n^3)$ for $K_n$ (more generally, $O(nm)$ for an $n$-vertex, $m$-edge graph); an
$O(n^3)$ formulation can alternatively be extracted from the multicommodity-flow technique of
\citet{Wong1980}. On the other side, the best general lower bound had long been the rank
or dimension bound $\Omega(n^2)$ via Yannakakis' factorization theorem \citep{Yannakakis1991},
so that
\[
  \Omega(n^2)\le \xc(P_{\ST}(K_n))\le O(n^3).
\]
Closing this gap is a notorious open problem (see e.g., \citet{KhoshkhahTheis2018}).
We show that the upper bound is tight up to a polylogarithmic factor. For general
background on extended formulations, we refer the interested reader to
\citep{Goemans2015,ConfortiCornuejolsZambelli2010,Kaibel2011}.

Recently, the second author showed that \emph{symmetric} extended formulations, i.e.,
formulations that respect the relabeling of the vertices of $K_n$, need $\binom n3$
inequalities for all $n\ge 13$, so that the symmetric extension complexity is $\Theta(n^3)$
\citep{Pokutta2026symmetric}. As discussed there, this does not resolve the ordinary
extension complexity: any formulation with $o(n^3)$ inequalities would have to break the
symmetry, and asymmetric formulations can be much smaller than symmetric ones, as the
permutahedron shows \citep{KaibelPashkovichTheis2011,Goemans2015}.

\begin{theorem}[Unrestricted extension complexity \leanverified]\label{thm:near-cubic}
Let $n$ be a positive integer with $\ln n\ge10^4$. Every linear extended formulation of
$P_{\ST}(K_n)$ with $r$ inequalities satisfies
\[
 r>\frac{n^3}{10^{90}(\ln n)^7}.
\]
\end{theorem}

The extended formulation is arbitrary: it may have any number of auxiliary variables and
equations, any real coefficients and any affine projection, and it need not be bounded; only
its inequalities are counted. Thus $\xc(P_{\ST}(K_n))=\Omega(n^3/\log^7n)$, and no fixed power of
$n$ can be saved: for all $\varepsilon,C>0$, every extended formulation has more than
$Cn^{3-\varepsilon}$ inequalities once $n$ is large enough. We have not optimized the
constants. The badge \leanverified{} indicates that a statement has been formalized in
Lean~4; see \cref{sec:formalization}.

\paragraph{One row size suffices.}
The slack of the subtour inequality of a set $S$ at a spanning tree $T$ is
$|S|-1-|E(T)\cap E(S)|$, the number of components of the forest $T[S]$ minus one. Let $M_n$
be the matrix of these slacks, with a row for every $S$ with $2\le|S|\le n-1$ and a column
for every spanning tree (\cref{sec:prelim}), and let $M_{n,s}$ be its restriction to the rows
with $|S|=s$. By the easy direction of Yannakakis' factorization theorem (\cref{lem:xc-rank}),
the extension complexity is at least the nonnegative rank $\rankp(M_{n,s})$, the smallest
number of nonnegative rank-one matrices with sum $M_{n,s}$. We prove the bound for a single
row size, and in a robust form: it survives the deletion of all rows that are connected in
any of up to $s/4$ prescribed spanning trees, which we call \emph{anchors}.

\begin{theorem}[A single layer after deleting tight rows \leanverified]\label{thm:nc-layer}
Let $\ln n\ge10^4$ and $n/16\le s\le n/8$, with $n,s$ positive integers. Choose any
$m\ge0$ spanning trees $T_1,\ldots,T_m$ of $K_n$ with $4m\le s$. Delete from $M_{n,s}$
every row $S$ for which $T_i[S]$ is connected for at least one $i$. The remaining matrix
has nonnegative rank at least
\[
 \left\lfloor\frac{n^3}{10^{90}(\ln n)^7}\right\rfloor+1.
\]
\end{theorem}

For example, for $s=\lfloor n/8\rfloor$ one may delete all rows that are connected in any of
$\lfloor n/32\rfloor$ given trees. Even without deletions, the self-scaled bound of
\citet{FawziParrilo2016}, which takes the values of the entries into account, is at most
$\mathrm e\,n(n-1)$ for every single row size (\cref{prop:tau-layer}). So \cref{thm:nc-layer}
also separates the nonnegative rank from the self-scaled bound.

\paragraph{Idea of the proof.}
Suppose that $M_{n,s}=\sum_{j=1}^rf_jv_j^\top$ with nonnegative vectors $f_j$, indexed by the
rows, and $v_j$, indexed by the trees. After seeing the vectors $f_j$, we choose a single tree
$T$. Its core is a path of $\Theta(\log n)$ centers with a short branch at each center, and the
remaining vertices are leaves (\cref{fig:nc-tree}). In the column of $T$ we compare rows that omit
one core vertex with rows that omit two adjacent core vertices. Since the edge between two
adjacent vertices is
lost only once, the exact slacks of these rows satisfy an identity with a surplus of exactly
one. On the other hand, we choose $T$ such that every single term satisfies the reverse
inequality up to a tiny error. The coefficient $v_j(T)$ of a term is the same in all rows of
the column, so summing over $j$ gives a contradiction. For a single term we use two kinds of
information. Fourier analysis controls how the averages of $f_j$ change when a core vertex is
omitted, except at at most three core vertices, and rows of the support of $f_j$ that are
connected in $T$ force $v_j(T)=0$. The tree is chosen at random, and the union bound over the $r$
terms succeeds as long
as $r\le n^3/(10^{90}\log^7n)$.

\paragraph{Rectangle covering.}
The first version of this paper proved the following weaker bound by a support-based argument,
with a much smaller explicit threshold. The same argument determines the order of the
rectangle covering number of the slack matrix.

\begin{theorem}[Double-broom bound \leanverified]\label{thm:main}
For every $n\ge2^{20}$, every extended formulation of $P_{\ST}(K_n)$ has at least
\[
  \Bigl\lfloor\frac1{25}\binom n2\Bigl(\Bigl\lfloor\tfrac14\log_2n\Bigr\rfloor-3\Bigr)\Bigr\rfloor
\]
inequalities. In particular,
$\xc(P_{\ST}(K_n))\ge\bigl(\tfrac1{200}-o(1)\bigr)\,n^2\log_2n$.
\end{theorem}

This bound is in fact the best possible for the type of argument used to prove it.
\citet{KhoshkhahTheis2018} gave a nondeterministic communication protocol of cost
$\log_2(n^2\log n)+O(1)$ for the support of the slack matrix of the spanning tree polytope,
i.e., a covering of the support by $O(n^2\log n)$ rectangles. They concluded that the
combinatorial lower bound can improve on the trivial bound by at most a logarithmic factor;
similarly, fooling sets give at most $O(n^2)$ \citep{KhoshkhahTheis2017fooling} and so does the
hyperplane separation bound for the canonical slack matrix \citep{Brugger2021}, as does the
common information bound of \citet{BP2013commInfoJour} as shown in \citet{PokuttaCommonInfoCeiling2026}. Our result
shows that the logarithmic factor is attained: the rectangle covering number, and even the
fractional rectangle covering number, of the support is $\Theta(n^2\log n)$
(\cref{cor:covering}). \citet[Section~3.6]{Aprile2018thesis} had noted that the upper bound of
Khoshkhah and Theis leaves room for an $\Omega(n^2\log n)$ lower bound by rectangle covering, and
suggested the weighting arguments used there for class covers; \cref{thm:main} is such a
bound. In particular, a lower bound of larger order requires arguments that go beyond the
support of the slack matrix, such as the proof of \cref{thm:near-cubic}.

\paragraph{Organization.}
\Cref{sec:prelim} collects the preliminaries, and \cref{sec:nc} proves
\cref{thm:nc-layer,thm:near-cubic}. \Cref{sec:broom} gives the
independent double-broom proof of \cref{thm:main}. \Cref{sec:limits} compares the nonnegative
rank with covering bounds and with the self-scaled bound, and discusses the remaining gap.
\Cref{sec:formalization} describes the formalization, and \cref{app:sparse} transfers the
lower bounds to sparse graphs through clique minors.

\subsection*{Related work}

We provide a brief overview of extended formulations in general and the spanning tree
question in particular; we refer to \citet{Pokutta2026symmetric} for a more detailed account.

\paragraph{Extended formulations and lower bounds.}
The modern theory of extended formulations was initiated by \citet{Yannakakis1991}, who
related extension complexity to nonnegative factorizations of slack matrices and proved the
first strong limitations for symmetric formulations. For general background we refer to the
surveys of \citet{ConfortiCornuejolsZambelli2010} and \citet{Kaibel2011}. The exponential lower
bounds for the traveling salesman and correlation polytopes \citep{fmptw2011,fmptw2011jour}
were obtained with rectangle covering arguments for a unique disjointness matrix, which were
subsequently simplified \citep{kaibel2015short} and made robust
\citep{braverman2013information,BP2013commInfo,BP2013commInfoJour}; the exponential bound for the
matching polytope by \citet{rothvoss2014matching,rothvoss2017matchingjour} required the
hyperplane separation bound, which goes beyond the support. The combinatorial lower bounds
(rectangle covering number, fooling sets) and their relation to the nonnegative rank are
discussed in detail by \citet{FioriniKaibelPashkovichTheis2013}. The fractional
rectangle covering number is at most the integral covering number, which is at most the
nonnegative rank. The self-scaled bound of \citet{FawziParrilo2016} also lower-bounds
nonnegative rank, but uses the values as well as the support of the matrix. We determine
its order for $M_n$ in \cref{prop:tau}.

\paragraph{Extended formulations for spanning trees.}
Edmonds' description \citep{Edmonds1970} is the starting point; \citet{Martin1991} and
\citet{Wong1980} give $O(n^3)$ formulations for $K_n$. Smaller formulations are known for
structured graph classes: \citet{FioriniHuynhJoretPashkovich2017} gave an
$O(g^{1/2}n^{3/2}+g^{3/2}n^{1/2})$ formulation for graphs of genus $g\ge1$, and
\citet{AprileFioriniHuynhJoretWood2021} obtained size $O(n^{3/2})$ for every proper minor-closed
class. For the independence polytopes of regular matroids, which include the graphic case,
\citet{AprileFiorini2022} proved a polynomial bound. For the spanning tree polytope of $K_n$ itself, \citet{KhoshkhahTheis2018,
KhoshkhahTheis2017fooling} showed that rectangle covers and fooling sets cannot go beyond
$O(n^2\log n)$ and $O(n^2)$, respectively, and \citet{Brugger2021} showed that the hyperplane
separation bound for the canonical slack matrix is $O(n^2)$; the same holds for the common
information bound \citep{PokuttaCommonInfoCeiling2026}. Before the first version of
this paper, superquadratic lower bounds were known only in restricted models: $\Omega(2^{n-o(n)})$ for simple extensions
\citep{KaibelWalter2015}, exponential lower bounds for relaxations without auxiliary variables
\citep{Weltge2015,KaibelWeltge2013}, and $\Theta(n^3)$ for symmetric extensions
\citep{Pokutta2026symmetric}. To the best of our knowledge, \cref{thm:main} was the first
superquadratic lower bound for general extended formulations.

\paragraph{Formalization.}
Both lower bounds have been formalized in Lean~4 \citep{deMouraUllrich2021} on top
of Mathlib \citep{mathlib2020}. The near-cubic proof extends our Lemmata entry
\citep{PelleritiPokuttaXc2026}, which builds on the entries on extended formulations
\citep{PokuttaEFCore2026} and on the spanning tree slack matrix \citep{PokuttaMinSplit2026}; see
\cref{sec:formalization}.

\section{Preliminaries}\label{sec:prelim}

We will now briefly recall necessary notions and notation. Throughout, $\log$ denotes the
natural logarithm, $[n]=\{1,\dots,n\}$, and for a finite set $X$ we write $\binom Xr$ for the
family of its $r$-element subsets.

For a finite set $\Omega$ and $0\le q\le1$ let $\mu_q=\mu_q^\Omega$ be the \emph{$q$-biased
measure} on the subsets of $\Omega$, under which every element is included independently with
probability $q$; a random set with this law is called \emph{$q$-random}, and for a family
$\cP\subseteq2^\Omega$ we write $\mu_q(\cP)$ for its measure.

\subsection{The spanning tree polytope and its slack matrix}

Let $K_n=([n],E_n)$ be the complete graph and $\Trees_n$ the set of its spanning trees. For
$S\subseteq[n]$ we write $E(S)$ for the set of edges with both endpoints in $S$, and for a tree
$T$ we write $T[S]$ for the induced forest on $S$. Let
\[
  \cS_n\defeq\{S\subseteq[n]: 2\le|S|\le n-1\}
\]
be the set of (indices of) subtour inequalities. The \emph{subtour slack matrix}
$M_n\in\R^{\cS_n\times\Trees_n}$ is given by
\[
  M_n(S,T)\defeq |S|-1-|E(T)\cap E(S)| .
\]
Since $T[S]$ is a forest on $|S|$ vertices, $M_n(S,T)$ is the number of connected components of
$T[S]$ minus one. In particular, $M_n(S,T)\ge0$ with equality if and only if $T[S]$ is
connected. A \emph{rectangle} is a set $\A\times\cB$ with $\A\subseteq\cS_n$ and
$\cB\subseteq\Trees_n$; it is \emph{positive} if $M_n(S,T)>0$ for all $(S,T)\in\A\times\cB$, i.e.,
if no row of $\A$ is connected in a tree of $\cB$.

\subsection{Extended formulations and rectangle covers}

An \emph{extension} of a polytope $P\subseteq\R^m$ is a polyhedron $Q\subseteq\R^d$ together
with an affine projection $\pi:\R^d\to\R^m$ such that $\pi(Q)=P$. Its size is the number of
inequalities in a description of $Q$; equations are not counted. The \emph{extension
complexity} $\xc(P)$ is the minimum size of an extension of $P$. We use the following lower
bound, which is the easy direction of Yannakakis' factorization theorem
\citep{Yannakakis1991,FioriniKaibelPashkovichTheis2013}. We include a short proof, since it needs
neither Edmonds' description nor the full factorization theorem; the inequalities only have to be
valid, not facet-defining.

\begin{lemma}[Extension complexity and nonnegative rank \leanverified]\label{lem:xc-rank}
Let $P=\conv\{v_j:j\in J\}$ for finitely many points $v_j\in\R^m$, at least two of them distinct,
and let $h_i:\R^m\to\R$, $i\in I$, be affine functions with $h_i(v_j)\ge0$ for all $i$ and $j$. Then
the matrix $S=(h_i(v_j))_{i\in I,j\in J}$ satisfies $\rankp(S)\le\xc(P)$.
\end{lemma}

\begin{proof}
Let $\pi:Q\to P$ be an extension, and write $Q=\{y\in L: g_\ell(y)\ge0,\ \ell\in[r]\}$ with an affine
subspace $L$ and affine functions $g_\ell$; choose $y_j\in Q$ with $\pi(y_j)=v_j$. We use the affine
form of Farkas' lemma \citep[Corollary~7.1h]{Schrijver1986}: if an affine function $f$ is
nonnegative on the nonempty polyhedron $Q$, then $f=\sum_\ell\lambda_\ell g_\ell+c$ on $L$ for some
$\lambda\in\R^r_{\ge0}$ and $c\ge0$; if moreover $f$ vanishes at some point of $Q$, then $c=0$, as
one sees by evaluating at that point. Each $h_i$ is nonnegative on $P$, since it is nonnegative at
the points $v_j$, so $f_i\defeq h_i\circ\pi=\sum_\ell\lambda_{i\ell}g_\ell+c_i$ on $L$ with
$\lambda_{i\ell},c_i\ge0$.

It remains to absorb the constants $c_i$. Since $P$ has two distinct points, there is a linear
function $w$ with $\Delta\defeq\max_Pw-\min_Pw>0$. The affine functions $w-\min_Pw$ and $\max_Pw-w$
are nonnegative on $P$ and vanish at some point of $P$, so their compositions with $\pi$ are
nonnegative on $Q$ and vanish at some point of $Q$. By the Farkas lemma they are nonnegative
combinations of the $g_\ell$ on $L$ without constant term, and their sum is the constant $\Delta$.
Hence $1=\sum_\ell\kappa_\ell g_\ell$ on $L$ for some $\kappa\in\R^r_{\ge0}$, and
$f_i=\sum_\ell(\lambda_{i\ell}+c_i\kappa_\ell)g_\ell$ on $L$. Evaluating at $y_j$ gives
\[
  S_{ij}=h_i(v_j)=f_i(y_j)=\sum_{\ell=1}^r(\lambda_{i\ell}+c_i\kappa_\ell)\,g_\ell(y_j),
\]
a nonnegative factorization of $S$ with $r$ terms. So $\rankp(S)\le r$ for every extension of $P$.
\end{proof}

The supports of the $r$ rank-one terms of this factorization are rectangles on which $S$ is
positive, and they cover the support of $S$. A cover of almost the same size also follows directly
from the face structure of $Q$, without Farkas' lemma:

\begin{remark}[Face covers \leanverified]\label{rem:face-cover}
In the situation of \cref{lem:xc-rank}, the support of $S$ is covered by at most $r+1$
rectangles on which $S$ is positive. With $Q$, $L$, $g_\ell$, $y_j$ and $f_i=h_i\circ\pi$ as in that proof,
$f_i$ is nonnegative on $Q$, and its zero set $Z_i=\{y\in Q:f_i(y)=0\}$ is a face of $Q$. Put
\[
  A_0=\{i: Z_i=\emptyset\},\ B_0=J,\qquad
  A_\ell=\{i:g_\ell\equiv0\text{ on }Z_i\},\ B_\ell=\{j: g_\ell(y_j)>0\}\quad(\ell\in[r]).
\]
If $i\in A_0$, then $h_i(v_j)=f_i(y_j)>0$ for all $j$. If $i\in A_\ell$ and $j\in B_\ell$, then
$y_j\notin Z_i$, hence $h_i(v_j)=f_i(y_j)>0$. Thus all $r+1$ rectangles are positive. Conversely,
let $h_i(v_j)>0$ and $Z_i\neq\emptyset$. A nonempty face of a polyhedron is the set of points of
the polyhedron at which all inequalities that are tight on the whole face are tight
(take a point of $Z_i$ at which every inequality that is not identically zero on $Z_i$ is
strict; it exists by averaging). Since $y_j\in Q\setminus Z_i$, some $g_\ell$ that vanishes on
$Z_i$ satisfies $g_\ell(y_j)>0$, i.e., $(i,j)\in A_\ell\times B_\ell$.
\end{remark}

\section{A near-cubic lower bound from one row size}\label{sec:nc}

In this section we prove \cref{thm:nc-layer}. \Cref{thm:near-cubic} follows: for $m=0$ and
$s=\lfloor n/8\rfloor$, the matrix $M_{n,s}$ is a slack matrix of valid inequalities for
$P_{\ST}(K_n)$, so $\xc(P_{\ST}(K_n))\ge\rankp(M_{n,s})$ by \cref{lem:xc-rank}.

Throughout the section, $n$ is a positive integer with $L=\ln n\ge10^4$, $s$ is an integer with
$n/16\le s\le n/8$, and $T_1,\ldots,T_m$ are spanning trees with $4m\le s$. We assume that the
matrix of \cref{thm:nc-layer} has a nonnegative factorization with $r$ terms, where
\begin{equation}\label{eq:nc-target}
  r\le\frac{n^3}{10^{90}L^7},
\end{equation}
and derive a contradiction.

\paragraph{Outline.}
Given the factorization, we choose a single spanning tree $T$. The row factors have already been
fixed and must work for every tree; a column considered in isolation would have nonnegative rank
at most one. The column of $T$ contains rows that omit one vertex of a fixed subtree, called the
core, and rows that omit two adjacent vertices, and the exact slacks of these rows satisfy an
identity with a surplus of one (\cref{sec:nc-column}). We show that every term of the
factorization satisfies the reverse inequality up to a tiny error. The coefficient of a term in
the column of $T$ is the same in all these rows, so summing over the terms contradicts the
surplus. To prove the reverse inequality for a term, we compare averages of its row factor over
rows whose core parts differ by one omitted vertex. Fourier analysis controls these changes
except at at most three core vertices for each term (\cref{sec:nc-charge,sec:nc-fourier}). At
the tips of the core this is not enough; there we use rows of the support of the factor that are
connected in $T$, which force the term to vanish on the column of $T$ (\cref{sec:nc-support}).
The tree is chosen at random (\cref{sec:nc-tree}), and the threshold on the number of terms is
dictated by the union bounds in this random choice. \Cref{sec:nc-repair} proves a sampling lemma
used along the way.

\subsection{Surviving rows and normalization}\label{sec:nc-setup}

The rows $S$ for which $T_i[S]$ is connected for some anchor $T_i$ have been deleted. We first
find many vertices all of whose $s$-subsets survive.

\begin{lemma}[Surviving rows \leanverified]\label{lem:nc-anchors}
There is a set $H'\subseteq[n]$ of at least $3n/4$ vertices such that $T_i[S]$ is disconnected
for all $S\in\binom{H'}s$ and $i\in[m]$.
\end{lemma}

\begin{proof}
Fix $i$. We find a set of at most $n/s$ vertices that meets every $s$-set $S$ for which
$T_i[S]$ is connected. Root $T_i$ at an arbitrary vertex. Such a set $S$ has a unique vertex
closest to the root, its \emph{top}, and all other vertices of $S$ are descendants of the top.
Among these sets choose one whose top is as deep as possible, record its top, and discard all the
sets that meet the chosen one. Repeat with the remaining sets until none is left. The chosen sets
are disjoint, so at most $n/s$ tops are recorded. Suppose that a discarded set $S'$ meets the
chosen set $S$, whose top is $t$, in a vertex $u$. Both $t$ and the top of $S'$ are ancestors of
$u$, and the top of $S'$ is not deeper than $t$. So $t$ lies on the path from the top of $S'$ to
$u$, and this path lies in $S'$ because $T_i[S']$ is connected. Hence every connected $s$-set
contains a recorded top. Removing the recorded tops of all $m$ anchors leaves at least
$n-mn/s\ge3n/4$ vertices.
\end{proof}

We now restrict the rows to $s$-subsets of $H'$; the columns still range over all spanning trees
of $K_n$. We use the parameters
\[
  k=\lceil100L\rceil,\qquad d=\Bigl\lfloor\frac n{10^6L}\Bigr\rfloor,\qquad\tau=n^{-500}.
\]
The tree will have $k$ branches, we will be able to discard $d$ vertices, and $\tau$ is the
error that we allow for a single term. All numerical estimates follow from the crude bound
\begin{equation}\label{eq:nc-growth}
  n\ge10^{320}L^{50},
\end{equation}
which holds because $n=e^L\ge L^{500}/500!$ and $L^{450}\ge10^{1800}\ge10^{320}\cdot500^{500}$.
For example, $k\le101L$, $2^{4k}\le e^{404L}=n^{404}$, $s\ge n/16\ge10^6k^2$ and $2s+d\le3n/4$.

Fix a set $H\subseteq H'$ of $2s+d$ vertices, which is possible as $2s+d\le3n/4$. The extra $d$
vertices leave room to discard vertices in \cref{sec:nc-support}. On the rows inside $H$ the factorization reads
\begin{equation}\label{eq:nc-products}
  M_n(S,T)=\sum_{j=1}^rf_j(S)\,v_j(T)\qquad\Bigl(S\in\binom Hs,\ T\in\Trees_n\Bigr)
\end{equation}
with nonnegative functions $f_j$ and $v_j$. We normalize the terms. If $f_j$ is not identically
zero on $\binom Hs$, divide it by its maximum there and multiply $v_j$ by the same number;
otherwise set $v_j=0$. Evaluating \cref{eq:nc-products} at a row where the normalized $f_j$
equals one shows $v_j(T)\le n$. We extend each $f_j$ by zero to all other subsets of $[n]$. Then
\[
  0\le f_j\le1\qquad\text{and}\qquad0\le v_j\le n .
\]
Let $\A_j=\{S:f_j(S)>0\}$ be the \emph{support} of $f_j$. Since all terms are nonnegative, a
single connected row in the support forces the term to vanish on the column:
\begin{equation}\label{eq:nc-zero}
  S\in\A_j\text{ and }T[S]\text{ is connected}\qquad\Longrightarrow\qquad v_j(T)=0 .
\end{equation}

\subsection{The column and a surplus of one}\label{sec:nc-column}

\begin{figure}[htbp]
\centering
\begin{tikzpicture}[x=1.6cm,y=.73cm,color=black,every label/.style={font=\small},
  setbox/.style={rounded corners=9pt,draw=slate!60,fill=slate!#1},
  setname/.style={font=\small,text=slate,anchor=north west,inner sep=0pt}]
  \draw[setbox=6]  (.52,2.35) rectangle (6.75,-4.25);                  \draw[setbox=12] (.62,1.8)  rectangle (6.65,-3.4);                   \draw[setbox=20,draw=slate!80,dashed] (.72,1.25) rectangle (6.55,-2.55); \node[setname] at (.65,2.23) {$F$};
  \node[setname] at (.75,1.68) {$B$};
  \node[setname] at (.85,1.13) {$I$};
  \foreach \i/\lab in {1/1,2/2,3/3,5/{k-1},6/k}{
    \node[hub,label=above:$c_{\lab}$] (c\i) at (\i,0) {};
    \node[hub,label=right:$y_{\lab}$] (y\i) at (\i,-1) {};
    \node[hub,label=right:$x_{\lab}$] (x\i) at (\i,-2) {};
    \node[hub,label=right:$e_{\lab}$] (a\i) at (\i,-3) {};
    \draw[spine] (c\i)--(y\i)--(x\i);
    \draw (x\i)--(a\i);
    \foreach \dx in {-.24,0,.24}{\node[vtx] (u) at (\i+\dx,-3.85) {}; \draw (a\i)--(u);}
  }
  \draw[spine] (c1)--(c2)--(c3) (c5)--(c6);
  \draw[spine,densely dotted] (c3)--(c5);
  \foreach \y in {-1,-2,-3,-3.85}{\node at (4,\y) {$\cdots$};}
  \foreach \y in {.6,-.2,-1}{\node[vtx] (u) at (.15,\y) {}; \draw (c1)--(u);}
\end{tikzpicture}
\caption{The tree used in the proof of \cref{thm:nc-layer}. The open vertices form the core
$B$. The vertices $c_i$, $y_i$, $x_i$ in the dashed region form the set $I$ of vertices that may be
omitted, and the thick edges are the edges $E$ between them; the endpoints $e_i$ are never omitted.
The free vertices, those of $F\setminus B$, are leaves of the endpoints, and each branch may own any
number of them. The vertices outside $F$ are leaves of $c_1$.}
\label{fig:nc-tree}
\end{figure}
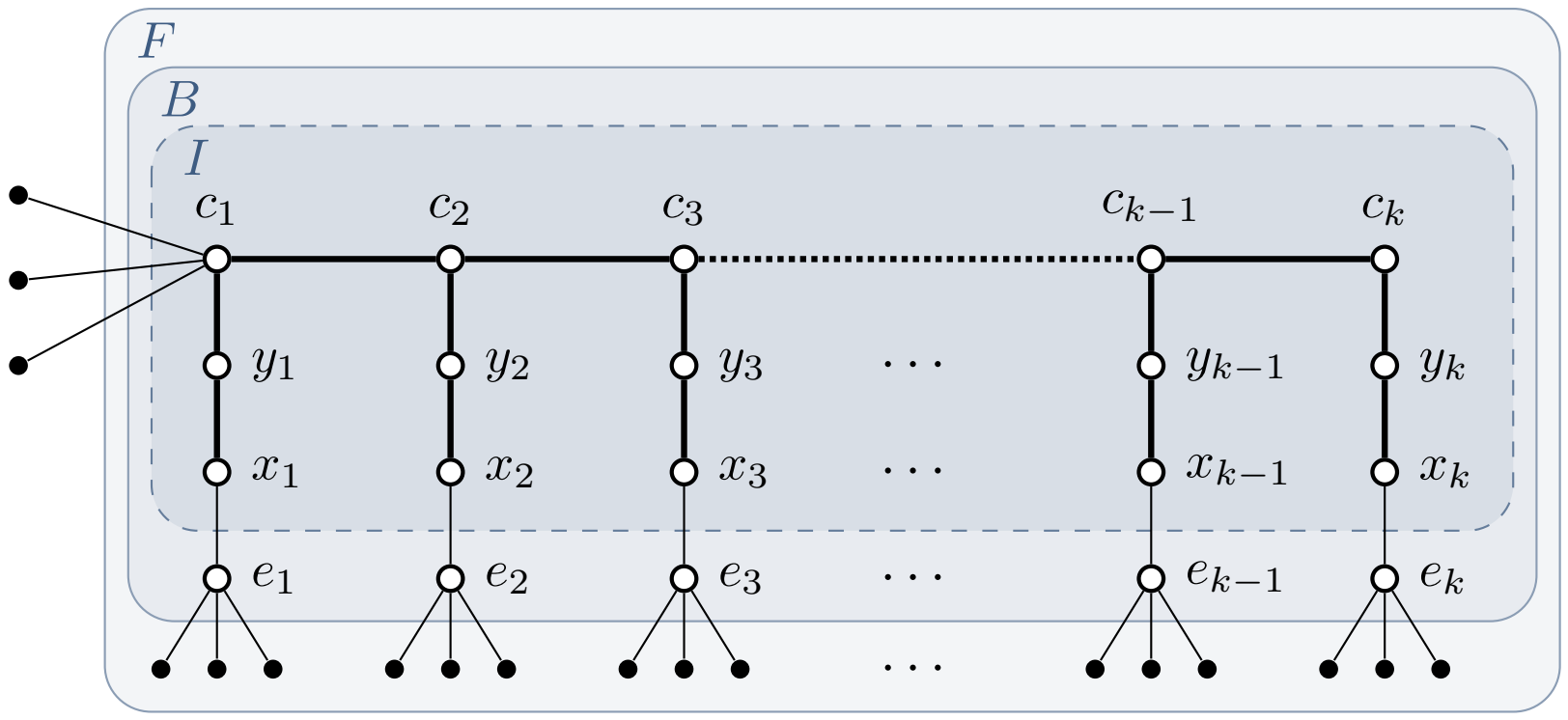

The core of the tree has a fixed shape (\cref{fig:nc-tree}); the vertices assigned to its
positions and the attachments of the leaves will depend on the factorization. The core has $4k$
positions. The \emph{centers} $c_1,\ldots,c_k$ form a path, and each center $c_i$ starts a
\emph{branch} $c_i$--$y_i$--$x_i$--$e_i$; we call $x_i$ its \emph{tip} and $e_i$ its
\emph{endpoint}. The vertices assigned to the core form a set $B$ of $4k$ vertices in a set
$F\subseteq H$ of $2s$ vertices; both are chosen later. Every vertex $z\in F\setminus B$, called
\emph{free}, is a leaf attached to the endpoint $e_{o(z)}$ of a branch $o(z)\in[k]$, its
\emph{owner}. Every vertex outside $F$ is a leaf attached to $c_1$. Let $I$ be the set of the $3k$
vertices $c_i$, $y_i$ and $x_i$, and let $E$ be the set of the $3k-1$ edges of $T$ with both
ends in $I$. Which branch owns a free vertex, and the vertices outside $F$, play no role
in the counting of this subsection; the owners are chosen in \cref{sec:nc-tree}, and both matter
only for the connected rows of \cref{sec:nc-support,sec:nc-tree}.

We consider the sets that consist of the core without a set $J\subseteq I$, together with a set
$Z$ of free vertices:
\[
  S=(B\setminus J)\cup Z\qquad(J\subseteq I,\ Z\subseteq F\setminus B).
\]
Endpoints are never omitted, so the free vertices of $S$ do not change the number of components:
$T[S]$ has as many components as $T[B\setminus J]$. Those of size $s$ are rows. For
$J=\varnothing$ there is one component.
Omitting a vertex $p\in I$ splits the tree $T[B]$ into as many components as $p$ has neighbors in
$B$, so if $|S|=s$, the slack of the row is
\[
  \sigma_p=\deg_{T[B]}(p)-1=
  \begin{cases}2&\text{if }p=c_i\text{ with }1<i<k,\\1&\text{otherwise.}\end{cases}
\]
Omitting both ends of an edge $pq\in E$ gives the slack $\sigma_p+\sigma_q-1$, because the edge
$pq$ is lost only once. In $\sum_{pq\in E}(\sigma_p+\sigma_q-1)$, the $k-1$ edges between centers
contribute $3k-5$, the edges $c_iy_i$ contribute $2k-2$ and the edges $y_ix_i$ contribute $k$.
Hence
\begin{equation}\label{eq:nc-unit}
  \sum_{p\in I}\sigma_p=4k-2\qquad\text{and}\qquad
  \sum_{p\in I}\sigma_p\cdot\sigma_p=6k-6=1+\sum_{pq\in E}(\sigma_p+\sigma_q-1).
\end{equation}
If every single omission $p$ is counted $\sigma_p$ times, the slacks of the single omissions thus
exceed the slacks of the double omissions along the edges of $E$ by exactly one.

To see how a single term behaves on these rows, we average over the free vertices. Let $S$ be a
uniformly random subset of $F$, which contains every vertex of $F$ independently with probability
$\frac12$, and for $J\subseteq I$ let
\[
  g_j(J)=\Exp\bigl[f_j(S)\bigm|S\cap B=B\setminus J\bigr],
\]
the average of $f_j((B\setminus J)\cup Z)$ over all $Z\subseteq F\setminus B$. We do not
condition on the size of $S$: as $f_j$ vanishes outside $\binom Hs$, only the sets $Z$ of size
$s-4k+|J|$ contribute. Let
\[
  \pi_\ell=\Prob\bigl[\Bin(2s-4k,\tfrac12)=s-4k+\ell\bigr]\qquad(\ell=1,2).
\]
By \cref{eq:nc-products} and the slacks computed above,
\begin{equation}\label{eq:nc-averages}
  \sum_{j=1}^rv_j(T)\,g_j(\{p\})=\sigma_p\,\pi_1\qquad\text{and}\qquad
  \sum_{j=1}^rv_j(T)\,g_j(\{p,q\})=(\sigma_p+\sigma_q-1)\,\pi_2
\end{equation}
for $p\in I$ and $pq\in E$. Moreover, $g_j(\varnothing)=0$ whenever $v_j(T)>0$, by
\cref{eq:nc-zero}, since the sets $B\cup Z$ are connected in $T$. For the rest of the section let
$\eta=1/(500k)$. The main step of the proof is the reverse of \cref{eq:nc-unit} for every single
term.

\begin{lemma}[Comparison on one tree \leanverified]\label{lem:nc-comparison}
The set $F$, the vertices assigned to the core positions, and the owners can be chosen such that
every $j$ with $v_j(T)>0$ satisfies
\[
  \sum_{p\in I}\sigma_p\,g_j(\{p\})\le(1+\eta)\sum_{pq\in E}g_j(\{p,q\})+(4k-2)\tau .
\]
\end{lemma}

\begin{proof}[Proof of \cref{thm:nc-layer} assuming \cref{lem:nc-comparison}]
For every $j$ with $v_j(T)>0$, multiply the inequality by $v_j(T)\le n$, and sum over these $j$.
The other terms do not contribute to \cref{eq:nc-averages}, so \cref{eq:nc-unit,eq:nc-averages}
give
\[
  (6k-6)\,\pi_1\le(1+\eta)(6k-7)\,\pi_2+(4k-2)rn\tau .
\]
The two binomial probabilities are almost equal: $\pi_2/\pi_1=(s-1)/(s-4k+2)\le1+\eta$, as
$s\ge10^6k^2$. Moreover, with $u=s-4k+1$, one way to obtain $u$ heads in $2s-4k$ fair tosses is
to obtain $u$ heads in the first $2u$ tosses and tails in the remaining $4k-2$ tosses. The central
binomial probability is at least $1/(2u+1)$, so $\pi_1\ge2^{-(4k-2)}/(2u+1)\ge n^{-405}$. Hence
$(4k-2)rn\tau\le n^{-495}\le\pi_1/4$, and dividing by $\pi_1$ gives
\[
  \tfrac34\le\bigl((1+\eta)^2-1\bigr)(6k-7)<6k\,(2\eta+\eta^2)<\tfrac1{40},
\]
a contradiction. So the matrix of \cref{thm:nc-layer} has no nonnegative factorization with at
most $n^3/(10^{90}L^7)$ terms.
\end{proof}

\subsection{Charging single omissions to edges}\label{sec:nc-charge}

Fix a term $j$ with $v_j(T)>0$, and let $p\in I$. If omitting a neighbor $q$ of $p$ in addition
to $p$ hardly changed $g_j$, we could charge $\sigma_p\,g_j(\{p\})$ to $\sigma_p$ of the edges
$pq$. A vertex of $I$ that is not a tip has $\sigma_p+1$ neighbors in $I$, one more than needed,
but a tip $x_i$ has only the neighbor $y_i$. No edge may be charged twice, and the total loss
must be small: the
surplus in \cref{eq:nc-unit} is one, while $E$ has $3k-1$ edges.

The tool for this is Fourier analysis on the subsets of $F$. The value $g_j(J)$ is the
average of $f_j$ over all subsets of $F$ with a prescribed intersection with $B$, and omitting a
further vertex $v$ affects only the Fourier coefficients of the sets that contain $v$
(\cref{sec:nc-fourier}). The Fourier expansion of $f_j$ on the subsets of $F$ provides a set $D_j$ of at most three core
vertices on which $f_j$ may depend strongly (\cref{lem:nc-lists}). Up to an additive error $\tau$,
omitting a vertex $v\notin D_j$ changes $g_j$ by a factor of at most $1+\frac1{50}$, and even by
at most $1+\eta$ unless some listed set $Y\subseteq B$ contains $D_j\cup\{v\}$. Since
$g_j(\varnothing)=0$, single omissions outside $D_j$ contribute almost nothing, and single
omissions inside $D_j$ can be charged to the edges that leave $D_j$. The lists are measured by
weighted sizes: for a family $\cS$ of sets and $t>0$ let
$|\cS|_t=\sum_{Y\in\cS}t^{|Y|}$. We use
\[
  \theta=\frac1{8\lceil1000L\rceil},\qquad w=\frac1{8k},\qquad\xi=\theta w^2,
\]
so that $\theta^{-1}\le10^4L$ and $\xi^{-1}=64k^2\theta^{-1}\le7\cdot10^9L^3$.

\begin{lemma}[Fourier lists \leanverified]\label{lem:nc-lists}
Let $F\subseteq H$ have $2s$ vertices. For every $j$ there are families $\cL_j\subseteq\mathcal W_j$
of subsets of $F$ with
\[
  |\cL_j|_\theta\le10^{40}L^2\qquad\text{and}\qquad|\mathcal W_j|_\xi\le10^{41}L^2
\]
such that the following holds for every core $B\subseteq F$ in which the members of
$\mathcal W_j$ contained in $B$ together contain at most three vertices. There is a set
$D_j\in\cL_j$ with $D_j\subseteq B$ such that for all $J,J'\subseteq I$ that differ only in a
vertex $v\notin D_j$,
\begin{enumerate}[label=(\roman*)]
\item\label{it:nc-coarse} $g_j(J)\le(1+\frac1{50})\,g_j(J')+\tau$, and
\item\label{it:nc-fine} $g_j(J)\le(1+\eta)\,g_j(J')+\tau$ if no $Y\in\cL_j$ satisfies
  $D_j\cup\{v\}\subseteq Y\subseteq B$.
\end{enumerate}
\end{lemma}

The second lemma says what the tree has to achieve; we prove it in \cref{sec:nc-tree}.

\begin{lemma}[The tree \leanverified]\label{lem:nc-tree}
There are a set $F\subseteq H$ of $2s$ vertices, an assignment of distinct vertices of $F$ to the
core positions, with image $B$, and owners such that, with the families of \cref{lem:nc-lists}
for this $F$, every $j$ satisfies the following.
\begin{enumerate}[label=(\alph*)]
\item\label{it:nc-a} The members of $\mathcal W_j$ contained in $B$ together contain at most three
  vertices.
\item\label{it:nc-b} No three-element member of $\cL_j$ contained in $B$ contains both ends of an
  edge in $E$.
\item\label{it:nc-c} If $v_j(T)>0$ and $\{x_i,y_i\}\in\cL_j$, then $g_j(\{x_i\})\le\tau$.
\end{enumerate}
\end{lemma}

\begin{proof}[Proof of \cref{lem:nc-comparison}]
Take $F$, the core and the owners from \cref{lem:nc-tree}. Fix $j$ with $v_j(T)>0$, and let $D=D_j$ be
given by \cref{lem:nc-lists}, which applies by \ref{it:nc-a}. Write $g=g_j$ and $\cL=\cL_j$. A
member of $\cL$ that is contained in $B$ and contains both ends of an edge $pq\in E$ equals
$\{p,q\}$: it has at most three vertices by \ref{it:nc-a}, and not exactly three by \ref{it:nc-b}.

If $p\in I\setminus D$, then \ref{it:nc-coarse} for $J=\{p\}$ and $J'=\varnothing$ gives
$g(\{p\})\le\tau$, as $g(\varnothing)=0$. A vertex $p\in I\cap D$ is charged only to edges
$pq\in E$ with $q\notin D$. We claim that
\begin{equation}\label{eq:nc-charge}
  \sigma_p\,g(\{p\})\le(1+\eta)\sum_{q\notin D:\ pq\in E}g(\{p,q\})+\sigma_p\tau
  \qquad(p\in I\cap D).
\end{equation}

\emph{Tips.} Let $p=x_i$, so that $\sigma_p=1$ and $y_i$ is the only neighbor of $p$ in $I$. If
$\{x_i,y_i\}\in\cL$, then $g(\{x_i\})\le\tau$ by \ref{it:nc-c}. Otherwise $y_i\notin D$, since
otherwise $D$ would equal $\{x_i,y_i\}$. For the same reason no member of $\cL$ contained in $B$
contains $D\cup\{y_i\}$, and \ref{it:nc-fine} gives $g(\{x_i\})\le(1+\eta)g(\{x_i,y_i\})+\tau$.

\emph{Other vertices with a neighbor in $D$.} Let $p$ be a vertex other than a tip with a
neighbor $q'\in I\cap D$. Then $D=\{p,q'\}$. A member of $\cL$ contained in $B$ that contains
$D\cup\{q\}$ for another
neighbor $q$ of $p$ would contain the edge $pq'$ and a further vertex, which is impossible. So
\ref{it:nc-fine} applies to each of the $\sigma_p$ neighbors $q\ne q'$ of $p$ in $I$, and summing
gives \cref{eq:nc-charge}.

\emph{Other vertices without a neighbor in $D$.} Then all $\sigma_p+1$ neighbors $q$ of $p$ in $I$
lie outside $D$, and \ref{it:nc-coarse} gives $g(\{p\})\le(1+\frac1{50})g(\{p,q\})+\tau$ for each
of them. Average these inequalities and multiply by $\sigma_p$. Since
$(1+\frac1{50})\sigma_p\le\sigma_p+1$, this gives \cref{eq:nc-charge}.

Now add \cref{eq:nc-charge} for $p\in I\cap D$ and $\sigma_pg(\{p\})\le\sigma_p\tau$ for
$p\in I\setminus D$. An edge used on the right has exactly one end in $D$, so no edge is charged
twice, and $g\ge0$. The errors add up to $(4k-2)\tau$ by \cref{eq:nc-unit}.
\end{proof}

\subsection{Fourier coefficients of a row factor}\label{sec:nc-fourier}

We prove \cref{lem:nc-lists}. Fix $F$ and $j$, and regard $f=f_j$ as a function on the subsets of
$F$. All expectations in this subsection refer to a uniformly random subset $S$ of $F$. For
$U\subseteq F$ let $\chi_U(S)=(-1)^{|U\setminus S|}$, and for a function $h$ on the subsets of $F$
let $\widehat h(U)=\Exp[h(S)\chi_U(S)]$; thus $\widehat h(\varnothing)=\Exp h$. Averaging $h$
against $\ind_{\{S\cap A=W\}}=2^{-|A|}\sum_{U\subseteq A}\chi_U(S)\chi_U(W)$ gives
\begin{equation}\label{eq:nc-subcube}
  \Exp\bigl[h(S)\bigm|S\cap A=W\bigr]=\sum_{U\subseteq A}\widehat h(U)\,\chi_U(W)
  \qquad(W\subseteq A\subseteq F).
\end{equation}
Moving a single vertex $v$ in or out of $W$ changes only the terms with $v\in U$. They are small
if all coefficients are small compared with the mean, but for $A=B$ there are $2^{4k}$ of them.
The following moment estimate shows that large coefficients of large sets are rare. We write
$\theta=1/(8q)$ with the integer $q=\lceil1000L\rceil$, and $\|P\|_t=(\Exp|P|^t)^{1/t}$ for a
function $P$ on the subsets of $F$.

\begin{lemma}[Weighted Fourier estimate \leanverified]\label{lem:nc-level}
Let $h$ map the subsets of $F$ to $[0,1]$, with mean $\mu\ge4^{-q}$. Then
$\sum_{U\subseteq F}\theta^{|U|}\,\widehat h(U)^2\le16\mu^2$.
\end{lemma}

\begin{proof}
We first bound the even moments of a function $P=\sum_Ua_U\chi_U$ with real coefficients:
\begin{equation}\label{eq:nc-moment}
  \|P\|_{2q}^2\le\sum_{U\subseteq F}(8q)^{|U|}a_U^2 .
\end{equation}
For real $a$ and $b$, the binomial theorem gives
\[
  \tfrac12\bigl((a+b)^{2q}+(a-b)^{2q}\bigr)=\sum_{t=0}^q\binom{2q}{2t}a^{2q-2t}b^{2t}
  \le\sum_{t=0}^q\binom qt a^{2q-2t}(8qb^2)^t=(a^2+8qb^2)^q,
\]
because $\binom{2q}{2t}/\binom qt=\prod_{\ell=0}^{t-1}\frac{2q-2\ell-1}{2\ell+1}\le(2q)^t$. We
prove \cref{eq:nc-moment} for every finite ground set in place of $F$, by induction on its size;
for the empty set it is an equality. Otherwise fix a vertex $z$ of the ground set and write
$P=P_0+\chi_{\{z\}}P_1$, where $P_0=\sum_{U\not\ni z}a_U\chi_U$ and
$P_1=\sum_{U\ni z}a_U\chi_{U\setminus\{z\}}$ do not depend on $z$. Averaging first over the sign
$\chi_{\{z\}}(S)=\pm1$, the two-point inequality gives
$\|P\|_{2q}^{2q}\le\Exp\bigl[(P_0^2+8qP_1^2)^q\bigr]$. By the triangle inequality in $L^q$,
\[
  \|P\|_{2q}^2\le\|P_0^2+8qP_1^2\|_q\le\|P_0\|_{2q}^2+8q\,\|P_1\|_{2q}^2 ,
\]
and the induction hypothesis for $P_0$ and $P_1$ proves \cref{eq:nc-moment}.

Now let $M=\sum_U\theta^{|U|}\widehat h(U)^2$ and $P=\sum_U\theta^{|U|}\widehat h(U)\chi_U$. Then
$\Exp[hP]=M$, and \cref{eq:nc-moment} with $8q\theta=1$ gives $\Exp[P^{2q}]\le M^q$. We may
assume $M>0$; let $R=2\sqrt M$. Since $0\le h\le1$, we have $hP\le Rh+P^{2q}/R^{2q-1}$ pointwise:
if $P\le R$, then $hP\le Rh$, and otherwise $hP\le P\le P^{2q}/R^{2q-1}$. Taking expectations,
\[
  M\le R\mu+\frac{M^q}{R^{2q-1}}=2\sqrt M\,\bigl(\mu+4^{-q}\bigr)\le4\sqrt M\,\mu,
\]
and hence $M\le16\mu^2$.
\end{proof}

\Cref{lem:nc-level} is a weighted form of the level-$k$ inequalities. An alternative route is
the $(p,2)$-hypercontractivity theorem of \citet{Bonami1970}; see \citet[Chapter~9]{ODonnell2014}.
Since $h^{1+\theta}\le h$ and $\mu\ge4^{-q}$, it gives even a better constant:
\[
  \sum_U\theta^{|U|}\,\widehat h(U)^2\le\bigl(\Exp h^{1+\theta}\bigr)^{2/(1+\theta)}
  \le\mu^{2/(1+\theta)}\le\mu^2\,4^{2q\theta}=\sqrt2\,\mu^2 .
\]

\emph{The lists.} For $D\subseteq F$ and $Q\subseteq D$ let $h_{D,Q}=f\cdot\ind_{\{S\cap D=Q\}}$,
and let $\mu_{D,Q}$ be its mean; we do not renormalize. Call $(D,Q)$ \emph{negligible} if
$2^{4k}\mu_{D,Q}\le\tau$. Otherwise $\mu_{D,Q}>\tau2^{-4k}\ge n^{-904}\ge4^{-q}$, and
\cref{lem:nc-level} applies to $h_{D,Q}$. For a non-negligible $(D,Q)$ and a nonempty
$U\subseteq F\setminus D$, we
call $U$ \emph{strong}, \emph{fine} or \emph{wide} at $(D,Q)$ if
\[
  1000\,|\widehat h_{D,Q}(U)|>\mu_{D,Q},\qquad 10^4k\,|\widehat h_{D,Q}(U)|>\mu_{D,Q}\qquad
  \text{or}\qquad 10^4k\,|\widehat h_{D,Q}(U)|>w^{|U|}\mu_{D,Q},
\]
respectively. Strong sets are fine, and fine sets are wide. Strong sets build the exceptional set
$D_j$; fine sets record the obstructions to the sharper comparison; wide sets control the total
contribution of the remaining coefficients. Let $\mathcal D$ be the smallest family
of subsets of $F$ that contains $\varnothing$ and contains $D\cup U$ whenever $D\in\mathcal D$,
$|D|\le2$, and $U$ is strong at $(D,Q)$ for some $Q\subseteq D$. Let $\cL_j$ consist of
$\mathcal D$ and of all sets $D\cup U$ with $D\in\mathcal D$, $|D|\le3$, and $U$ fine at $(D,Q)$ for
some $Q\subseteq D$. Define $\mathcal W_j$ in the same way, with wide sets instead of fine sets.
Then $\mathcal D\subseteq\cL_j\subseteq\mathcal W_j$. Only the construction of $\mathcal D$ is
recursive; the fine and wide sets are added in a single step.

\emph{Their weighted sizes.} Let $(D,Q)$ be non-negligible, and write $h=h_{D,Q}$ and
$\mu=\mu_{D,Q}$. For $\kappa>0$ and $0<\omega\le1$, squaring the condition
$\kappa|\widehat h(U)|>\omega^{|U|}\mu$ and applying \cref{lem:nc-level} gives
\begin{equation}\label{eq:nc-threshold}
  \sum_{U:\ \kappa|\widehat h(U)|>\omega^{|U|}\mu}(\theta\omega^2)^{|U|}
  \le\frac{\kappa^2}{\mu^2}\sum_U\theta^{|U|}\,\widehat h(U)^2\le16\kappa^2 .
\end{equation}
Every member of $\mathcal D$ is reached from $\varnothing$ in at most three steps $D\to D\cup U$
with $|D|\le2$ and $U$ strong, as the size grows in every step. Since $U\cap D=\varnothing$, the
weight of $D\cup U$ at $\theta$ is $\theta^{|D|}\theta^{|U|}$, and counting a set more than once
only increases our upper bounds. A set $D$ with $|D|\le2$ has at
most four subsets $Q$, so by \cref{eq:nc-threshold} with $\kappa=1000$ and $\omega=1$, every step
multiplies the weighted size at $\theta$ by at most $64\cdot10^6$. Hence
$|\mathcal D|_\theta\le\sum_{\ell=0}^3(64\cdot10^6)^\ell\le10^{24}$. A set $D\in\mathcal D$ with
$|D|\le3$ has at most eight subsets $Q$, so by \cref{eq:nc-threshold} with $\kappa=10^4k$ the fine
sets add at most $128\cdot10^8k^2\,|\mathcal D|_\theta$ to the weighted size at $\theta$. With
$\omega=w$, and as $\xi\le\theta$, the wide sets add at most as much at $\xi$. Since $k\le101L$,
both $|\cL_j|_\theta$ and $|\mathcal W_j|_\xi$ are at most
$10^{24}(1+128\cdot10^8k^2)\le10^{40}L^2$.

\emph{The comparisons.} Let $B$ be a core such that the members of $\mathcal W_j$ contained in $B$
have a union $\Lambda$ with at most three vertices. Let $D_j$ be a member of $\mathcal D$ of
maximum cardinality contained in $B$; it exists as $\varnothing\in\mathcal D$, and $|D_j|\le3$ as
$D_j\in\mathcal W_j$ implies $D_j\subseteq\Lambda$.
Let $J,J'\subseteq I$ differ only in a vertex $v\notin D_j$. They agree on $D_j$; let
$Q=D_j\setminus J$, and write $h=h_{D_j,Q}$ and $\mu=\mu_{D_j,Q}$. By \cref{eq:nc-subcube}, applied
to $h$ and $A=B\setminus D_j$,
\begin{equation}\label{eq:nc-series}
  g_j(J)=2^{|D_j|}\sum_{U\subseteq B\setminus D_j}\widehat h(U)\,\chi_U(B\setminus J),
\end{equation}
where the factor $2^{|D_j|}$ compensates for the indicator in $h$; the same holds for $J'$. If
$(D_j,Q)$ is negligible, then $g_j(J),g_j(J')\le2^{4k}\mu\le\tau$, and \ref{it:nc-coarse} and
\ref{it:nc-fine} hold. Otherwise let $\varnothing\ne U\subseteq B\setminus D_j$. If
$U\not\subseteq\Lambda$, then $D_j\cup U\subseteq B$ is not contained in $\Lambda$, so
$D_j\cup U\notin\mathcal W_j$; hence $U$ is not wide and $|\widehat h(U)|\le w^{|U|}\mu/(10^4k)$. If
$U\subseteq\Lambda$, then $|D_j|\le2$, and $U$ is not
strong, since otherwise $D_j\cup U$ would be a larger member of $\mathcal D$ contained in $B$; so
$|\widehat h(U)|\le\mu/1000$. In both cases
\[
  |\widehat h(U)|\le\frac\mu{1000}\bigl(w^{|U|}+\ind_{\{U\subseteq\Lambda\}}\bigr),
  \qquad\text{and}\qquad
  \sum_{\varnothing\ne U\subseteq B\setminus D_j}\bigl(w^{|U|}+\ind_{\{U\subseteq\Lambda\}}\bigr)
  \le(1+w)^{4k}-1+2^3<9,
\]
since $(1+w)^{4k}\le e^{1/2}$. By \cref{eq:nc-series}, $g_j(J')\ge2^{|D_j|}\mu(1-\frac9{1000})$.
In the difference $g_j(J)-g_j(J')$ only the sets $U\ni v$ remain, each contributing at most
$2^{|D_j|}\cdot2|\widehat h(U)|$. Hence
$g_j(J)-g_j(J')\le2^{|D_j|}\cdot\frac{18\mu}{1000}\le\frac{18}{991}\,g_j(J')$, which proves
\ref{it:nc-coarse}. Under the hypothesis of \ref{it:nc-fine}, no set $U\ni v$ is fine, as $D_j\cup U$
would be a member of $\cL_j$ between $D_j\cup\{v\}$ and $B$. So every $U\ni v$ satisfies the
bound above with $10^4k$ in place of $1000$, and
$g_j(J)-g_j(J')\le\frac{18}{9910k}\,g_j(J')\le\eta\,g_j(J')$.

\subsection{Connected rows in the supports}\label{sec:nc-support}

It remains to prove \cref{lem:nc-tree}, which we do in \cref{sec:nc-tree}: we have to choose one tree for which
\ref{it:nc-a}--\ref{it:nc-c} hold for all terms at once.
Properties \ref{it:nc-a} and \ref{it:nc-b} concern sets of three or four vertices, and the weighted
sizes of the lists allow a union bound over the $r$ terms. Property \ref{it:nc-c} is different.
Call branch $i$ \emph{exceptional} for $j$ if $\{x_i,y_i\}\in\cL_j$. For random positions, a fixed
pair lies at $\{x_i,y_i\}$ with probability about $(2s)^{-2}$. As $|\cL_j|_\theta=O(L^2)$ and
$\theta^{-1}=O(L)$, our bounds allow of the order of $rkL^4/n^2$ exceptional pairs $(j,i)$ on
average, which can be as large as $n/L^2$. So we cannot avoid exceptional pairs. Instead, for each
of them we either show that $g_j(\{x_i\})$ is negligible or find a row $S\in\A_j$ that is connected
in $T$, so that $v_j(T)=0$ by \cref{eq:nc-zero}.

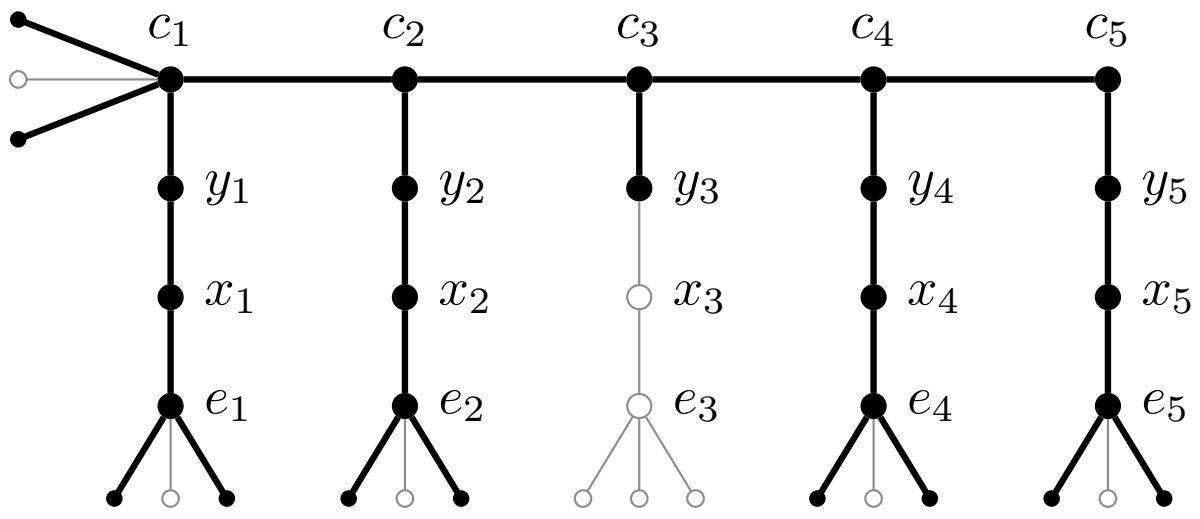
\begin{figure}[htbp]
\centering
\begin{tikzpicture}[x=1.55cm,y=.72cm,every node/.style={font=\small},
  inS/.style={circle,draw,fill=black,inner sep=1.6pt},
  outS/.style={circle,draw=black!45,fill=white,inner sep=1.6pt},
  lin/.style={circle,fill=black,inner sep=1.1pt},
  lout/.style={circle,draw=black!45,fill=white,inner sep=1.1pt}]
  \foreach \i in {1,...,5}{\node[inS,label=above:$c_{\i}$] (c\i) at (\i,0) {};}
  \draw[very thick] (c1)--(c2)--(c3)--(c4)--(c5);
  \foreach \i in {1,2,4,5}{
    \node[inS,label=right:$y_{\i}$] (y\i) at (\i,-1) {};
    \node[inS,label=right:$x_{\i}$] (x\i) at (\i,-2) {};
    \node[inS,label=right:$e_{\i}$] (e\i) at (\i,-3) {};
    \draw[very thick] (c\i)--(y\i)--(x\i)--(e\i);
    \draw[very thick] (e\i)--(\i-.24,-3.85) node[lin] {};
    \draw[black!45] (e\i)--(\i,-3.85) node[lout] {};
    \draw[very thick] (e\i)--(\i+.24,-3.85) node[lin] {};
  }
  \node[inS,label=right:$y_3$] (y3) at (3,-1) {};
  \node[outS,label=right:$x_3$] (x3) at (3,-2) {};
  \node[outS,label=right:$e_3$] (e3) at (3,-3) {};
  \draw[very thick] (c3)--(y3);
  \draw[black!45] (y3)--(x3)--(e3);
  \foreach \dx in {-.24,0,.24}{\draw[black!45] (e3)--(3+\dx,-3.85) node[lout] {};}
  \draw[very thick] (c1)--(.35,.55) node[lin] {};
  \draw[black!45] (c1)--(.35,0) node[lout] {};
  \draw[very thick] (c1)--(.35,-.55) node[lin] {};
\end{tikzpicture}
\caption{A row $S$ (filled vertices) for the exceptional branch $i=3$, here with $k=5$. It
omits $x_3$ and $e_3$, and here contains $y_3$; all other core vertices belong to $S$. The free
vertices of $S$ are leaves of endpoints $e_\ell$ with $\ell\ne3$, and its vertices outside $F$
are leaves of $c_1$. Hence $T[S]$ (thick) is connected, and the term vanishes on the column of
$T$. The free vertices owned by branch $3$ cannot belong to $S$.}
\label{fig:nc-witness}
\end{figure}

We look for a row of the support whose core part is $B\setminus\{x_i,e_i\}$ or
$B\setminus\{x_i,y_i,e_i\}$ (\cref{fig:nc-witness}); both induce a subtree of $T$. Unlike the
rows of \cref{sec:nc-column}, such a row may contain vertices of $H\setminus F$, which are leaves of
$c_1$. To keep the row connected, each of its free vertices must have an owner different from $i$.
This is the main difficulty: a branch may be
exceptional for many terms, and the rows found for all of them must not exclude owner $i$ for every
free vertex. We therefore look for all the rows at branch $i$ inside one common random set $R_i$ of
density $\frac78$, enlarged by a few vertices that depend on the term. Then a free vertex is
excluded from owner $i$ with probability about $\frac78$, independently for the $k$ branches, and
with $k\ge100\ln n$ branches every free vertex keeps an owner.

The following lemma provides these rows, before any tree is chosen. We use the parameters
\[
  a=4k-3,\qquad K=\lceil10^4L\rceil,\qquad\rho=\frac{10^{14}L^2}n,\qquad
  \delta=\frac{n^2}{10^{60}L^4},\qquad\nu=n^{-1000}.
\]
Here $a$ counts the core vertices in $B\setminus\{x_i,y_i,e_i\}$, which such a row must contain,
$K$ bounds the number of added vertices, and $\rho$ is a failure probability. We also use
$\gamma=n^{-2000}$.

\begin{lemma}[Support witnesses \leanverified]\label{lem:nc-support}
There are a set $F\subseteq H$ of $2s$ vertices, sets $X_j\subseteq H$ of \emph{active} vertices,
and, for all $j$ and $x\in X_j$, maps $\Delta_{jx}$ from the subsets of $[n]$ to the subsets of
$H\setminus\{x\}$ with $|\Delta_{jx}(R)|\le K$, with the following properties. Let $R$ be a
$\frac78$-random subset of $[n]$, let $C$ be an independent uniformly random $a$-subset of $F$, and
let $\Delta_j(R)=\bigcup_{x\in X_j}\Delta_{jx}(R)$.
\begin{enumerate}[label=(\roman*)]
\item\label{it:nc-witness} For $x\in X_j$, with probability at least $1-2\rho$ some $S\in\A_j$
  satisfies $C\subseteq S\subseteq C\cup R\cup\Delta_{jx}(R)$.
\item\label{it:nc-load} For every $z\in F$, we have $\sum_{j=1}^r\Prob[z\in\Delta_j(R)]\le\delta$.
\item\label{it:nc-inactive} For $x\in F\setminus X_j$ and a uniformly random subset $Z$ of $F$,
  we have $\Prob[Z\in\A_j,\ x\notin Z]\le\nu$.
\end{enumerate}
\end{lemma}

In \ref{it:nc-witness} the row $S$ omits $x$ whenever $x\notin C\cup R$, as $\Delta_{jx}(R)$ never
contains $x$. The active vertices for $j$ are those for which the rows of $\A_j$ that omit $x$ are
not too rare, and \ref{it:nc-inactive} says that omitting another vertex leaves almost nothing of
$f_j$. Property \ref{it:nc-load} bounds how often the added vertices of all terms hit a given
vertex. The basic tool is the following statement about a single family of rows; we prove it in
\cref{sec:nc-repair}.

\begin{lemma}[Repairing a random set \leanverified]\label{lem:nc-repair}
Let $G\subseteq H$ with $2s\le|G|\le2s+d$, and let $\cB\subseteq\binom Gs$ with
$|\cB|\ge\gamma\binom{|G|}s$. There is a map $\Delta$ from the subsets of
$[n]$ to the subsets of $\bigcup\cB$ with $|\Delta(R)|\le K$ such that the following holds for a
$\frac78$-random subset $R$ of $[n]$ and an independent uniformly random $a$-subset $C$ of $G$:
with probability at least $1-\rho/2$, some $S\in\cB$ satisfies
$C\subseteq S\subseteq C\cup R\cup\Delta(R)$.
\end{lemma}

\begin{proof}[Proof of \cref{lem:nc-support}]
For $G\subseteq H$ and a vertex $x$, let $\A_j^x(G)$ be the family of rows $S\in\A_j$ with
$S\subseteq G$ and $x\notin S$. We activate vertices one at a time and maintain a \emph{pool}
$G\subseteq H$; at the end, $F$ will be a subset of the pool. Initially $G=H$ and no vertex is
active; while $X_j=\varnothing$, the set $\Delta_j(R)$ is empty.

\emph{Maps.} When a vertex $x$ becomes active for $j$, we store the map $\Delta_j^x$ given by
\cref{lem:nc-repair} for the current pool $G$ and the family $\A_j^x(G)$; it never adds $x$. The
first map stored for $j$ is also kept as the \emph{main map} $\Delta_j^0$ of $j$. As
$\A_j^x(G)\subseteq\A_j$, it also provides rows of $\A_j$. A separate map for every active vertex
would add too many vertices. Instead we let
\[
  \Delta_{jx}(R)=\begin{cases}\Delta_j^x(R)&\text{if }x\in\Delta_j^0(R),\\
  \Delta_j^0(R)&\text{otherwise.}\end{cases}
\]
This set never contains $x$, and
$\Delta_j(R)\subseteq\Delta_j^0(R)\cup\bigcup_{x\in X_j\cap\Delta_j^0(R)}\Delta_j^x(R)$ has at
most $K(K+1)$ vertices. Activating further vertices does not change the stored maps, so
$\Delta_j(R)$ can only grow. The rows supplied by a stored map need not lie in later, smaller
pools; they only need to belong to $\A_j$.

\emph{Loads.} The \emph{load} of a vertex $z$ is $\lambda(z)=\sum_j\Prob[z\in\Delta_j(R)]$, and the
pool consists of the vertices $z\in H$ with $\lambda(z)\le\delta$. Loads can only grow, so the pool
can only shrink. The total load is
$\sum_z\lambda(z)=\sum_j\Exp|\Delta_j(R)|\le rK(K+1)\le d\delta$, by \cref{eq:nc-target},
$K(K+1)\le2\cdot10^8L^2$ and $d\ge n/(2\cdot10^6L)$. Hence at most $d$ vertices leave the pool,
and it always has at least $2s$ vertices.

\emph{Activation.} As long as there are $j$ and a vertex $x$ of the pool $G$ that is not active for
$j$ with $|\A_j^x(G)|\ge\gamma\binom{|G|}s$, we activate $x$ for $j$ and update the pool. Every
pair $(j,x)$ is activated at most once, so this process stops. At the end,
$|\A_j^x(G)|<\gamma\binom{|G|}s$ for every $j$ and every $x\in G\setminus X_j$.

\emph{Choice of $F$.} Choose $F\subseteq G$ uniformly at random among the sets of size $2s$. For
$x\in G\setminus X_j$ and a uniformly random subset $Z$ of $F$, the event that $Z\in\A_j$ and
$x\notin Z$ means $Z\in\A_j^x(G)$, and in particular $|Z|=s$. Given $|Z|=s$, the set $Z$ is a
uniformly random $s$-subset of $G$. Averaged over $F$, the probability of the event is therefore
less than $\gamma$. Summing over the at most $rn$ pairs $(j,x)$ gives an expected total of at most
$rn\gamma\le\nu$, so we can fix $F$ for which all these probabilities are at most $\nu$. This
proves \ref{it:nc-inactive}, and \ref{it:nc-load} holds as $F$ lies in the pool.

\emph{Property \ref{it:nc-witness}.} Call an $a$-subset $C$ of the pool a \emph{request}. For a
fixed map, the expected number of failed requests cannot increase when the pool shrinks or the
family of allowed rows grows, so we count failures before normalizing. For a pool $G$, a family
$\cB$ and a map $\Delta$ let
\[
  N_G(\cB,\Delta)=\sum_{C\in\binom Ga}\Prob\bigl[\text{no }S\in\cB\text{ satisfies }
  C\subseteq S\subseteq C\cup R\cup\Delta(R)\bigr].
\]
Then $N_{G'}(\cB',\Delta)\le N_G(\cB,\Delta)$ for $G'\subseteq G$ and $\cB'\supseteq\cB$. When
$\Delta_j^x$ is stored for the pool $G$, \cref{lem:nc-repair} gives
$N_G(\A_j^x(G),\Delta_j^x)\le\frac\rho2\binom{|G|}a\le\rho\binom{2s}a$. Here
$\binom{|G|}a\le2\binom{2s}a$, because a uniformly random $a$-subset of $G$ avoids a fixed set of
$|G|-2s\le d$ vertices with probability at least $1-ad/(2s)\ge\frac12$. Hence both
$N_F(\A_j,\Delta_j^x)$ and $N_F(\A_j,\Delta_j^0)$ are at most $\rho\binom{2s}a$. Whenever
$\Delta_{jx}$ fails, one of these two maps fails, so $N_F(\A_j,\Delta_{jx})\le2\rho\binom{2s}a$,
which is \ref{it:nc-witness}.
\end{proof}

\subsection{Choosing the tree}\label{sec:nc-tree}

We now choose the tree at random and prove \cref{lem:nc-tree}.

\begin{proof}[Proof of \cref{lem:nc-tree}]
Let $F$, the sets $X_j$ and the maps $\Delta_{jx}$ be given by \cref{lem:nc-support}, and let
$\cL_j\subseteq\mathcal W_j$ be the families of \cref{lem:nc-lists} for this $F$. We assign random
vertices to the core positions and sample auxiliary random sets; then we choose an owner for each
free vertex.

\emph{The experiment.} Each of the $4k$ positions $c_i,y_i,x_i,e_i$ of the core receives an
independent uniformly random vertex of $F$. If two positions receive the same vertex, we speak of a
\emph{collision}. We use independent positions rather than a random injection because the
independence of different branches is needed for the owners. Until collisions have been excluded,
$B$ denotes the image of the core positions; it may have fewer than $4k$ vertices. Given the
positions, let $R_i$ be a $\frac78$-random subset of $[n]\setminus\{x_i,e_i\}$ for every branch
$i$, independently for different branches. Call branch $i$ \emph{exceptional} for $j$ if
$x_i\ne y_i$ and $\{x_i,y_i\}\in\cL_j$, and let $C_i$ be the image of the $a$ positions other than
$x_i$, $y_i$ and $e_i$. A vertex $z$ is \emph{blocked} at branch $i$ if $z\in R_i$, or if
$z\in\Delta_j(R_i)$ for some $j$ for which $i$ is exceptional.

A fixed $u$-set of vertices lies in the image of $t$ given positions with probability at most
$(t/2s)^u$. Hence, if a family $\cS$ satisfies $|\cS|_\zeta\le M$ and $t\le2s\zeta$, some member
of $\cS$ with at least $u$ vertices lies in the image of $t$ given positions with probability at
most $M(t/(2s\zeta))^u$. With the bounds of \cref{lem:nc-lists}, $1/(2s)\le8/n$ and
\cref{eq:nc-growth}, this gives the following estimates, for every $j$:
\begin{itemize}
\item a two-element member of $\cL_j$ is the image of two given positions with probability at most
  $\alpha_2=10^{51}L^4/n^2$;
\item a three-element member of $\cL_j$ is the image of three given positions with probability at
  most $\alpha_3=10^{57}L^5/n^3$;
\item a member of $\mathcal W_j$ with at least four vertices lies in $B$ with probability at most
  $10^{95}L^{18}/n^4$, as $10^{41}L^2\bigl(4k/(2s\xi)\bigr)^4\le10^{95}L^{18}/n^4$.
\end{itemize}
Moreover, let $\Lambda'_j$ be the union of all members of $\mathcal W_j$ with at most three
vertices; this set is fixed before the positions are sampled. Each such member contributes at
least $\xi^3$ to $|\mathcal W_j|_\xi$, so $|\Lambda'_j|\le3\cdot10^{41}L^2\xi^{-3}$, and four
vertices of $\Lambda'_j$ lie in $B$ with probability at most
$(4k|\Lambda'_j|/(2s))^4\le9\cdot10^{299}L^{48}/n^4$. If neither of the last two events occurs,
then every member of $\mathcal W_j$ contained in $B$ lies in $\Lambda'_j\cap B$, and \ref{it:nc-a}
holds for $j$. So \ref{it:nc-a} fails for $j$ with probability at most $\alpha_4=10^{300}L^{48}/n^4$.

\emph{The failures.} We show that with positive probability none of the following failures occurs.
\begin{enumerate}[label=(F\arabic*)]
\item\label{it:nc-f1} There is a collision.
\item\label{it:nc-f2} Property \ref{it:nc-a} fails for some $j$.
\item\label{it:nc-f3} Property \ref{it:nc-b} fails for some $j$, and there is no collision.
\item\label{it:nc-f4} For some $j$ and some branch $i$ that is exceptional for $j$ with
  $x_i\in X_j$, we have $|C_i|=a$, and either no $S\in\A_j$ satisfies
  $C_i\subseteq S\subseteq C_i\cup R_i\cup\Delta_{jx_i}(R_i)$, or $e_i\in\Delta_{jx_i}(R_i)$.
\item\label{it:nc-f5} Some vertex of $F$ is blocked at every branch.
\end{enumerate}
Without conditioning on the absence of the other failures, their probabilities are bounded as
follows; the values use \cref{eq:nc-target,eq:nc-growth}.
\begin{center}
\begin{tabular}{lll}
\toprule
failure & bound & value\\
\midrule
\ref{it:nc-f1} & $\binom{4k}2/(2s)$ & $\le10^6L^2/n$\\
\ref{it:nc-f2} & $r\alpha_4$ & $\le10^{-28}$\\
\ref{it:nc-f3} & $12rk^2\alpha_3$ & $\le10^{-27}$\\
\ref{it:nc-f4} & $64rk\,\alpha_2\,(2\rho+K/(2s))$ & $\le10^{-20}$\\
\ref{it:nc-f5} & $2s\,(15/16)^k$ & $\le n^{-5}$\\
\bottomrule
\end{tabular}
\end{center}
The bound for \ref{it:nc-f2} was shown above. For \ref{it:nc-f3}: without collisions, a violation of
\ref{it:nc-b} is a three-element member of $\cL_j$ at the two positions of an edge of $E$ and one
further position, and there are at most $(3k-1)(4k-2)\le12k^2$ choices of these positions.

For \ref{it:nc-f4}, fix $j$ and $i$, and condition on the vertices at the positions $x_i$ and $y_i$.
Branch $i$ is exceptional for $j$ with probability at most $\alpha_2$, and we may assume that it is
and that $x_i\in X_j$. The other $4k-2$ positions are still independent and uniform. Let $R$ be a
$\frac78$-random subset of $[n]$, independent of all positions. Conditional on $|C_i|=a$, the set
$C_i$ is a uniformly random $a$-subset of $F$, independent of $R$; note that we have not
conditioned $C_i$ to avoid $x_i$ and $y_i$. By \cref{lem:nc-support}\ref{it:nc-witness}, the row is
therefore missing with probability at most $2\rho$ if $R$ is used instead of $R_i$. As $e_i$ is
uniform in $F$ and independent of $R$, we have $e_i\in\Delta_{jx_i}(R)$ with probability at most
$K/(2s)$. For fixed positions, $R_i$ is distributed as $R$ conditioned on $x_i,e_i\notin R$, an
event of probability at least $\frac1{64}$. So any event has probability at most $64$ times larger
with $R_i$ than with $R$, and \ref{it:nc-f4} has probability at most $64\alpha_2(2\rho+K/(2s))$ for
each of the $rk$ pairs $(j,i)$.

For \ref{it:nc-f5}, fix $z\in F$. For fixed positions, the same comparison of $R_i$ with $R$ shows
that $z$ is blocked at branch $i$ with probability at most
$\frac78+64\sum_j\Prob[z\in\Delta_j(R)]$, where the sum is over the terms $j$ for which $i$ is
exceptional. Given the positions, the masks $R_i$ are independent, so we may multiply these bounds
over the branches. Then we average over the positions: the $i$th bound depends only on the
vertices at $x_i$ and $y_i$, and these pairs are independent for different branches. By
\cref{lem:nc-support}\ref{it:nc-load}, the vertex $z$ is therefore blocked at every branch with
probability at most
\[
  \Bigl(\frac78+64\,\alpha_2\sum_{j=1}^r\Prob[z\in\Delta_j(R)]\Bigr)^k
  \le\Bigl(\frac78+64\,\alpha_2\delta\Bigr)^k\le\Bigl(\frac{15}{16}\Bigr)^k,
\]
since $\alpha_2\delta\le10^{-9}$. Finally $2s(15/16)^k\le ne^{-k/16}\le n^{-5}$.

The bounds in the table add up to less than one, so we can fix an outcome without failures and
give every free vertex $z$ an owner $o(z)$ at which $z$ is not blocked. Properties \ref{it:nc-a}
and \ref{it:nc-b} hold. For \ref{it:nc-c}, let $v_j(T)>0$ and $\{x_i,y_i\}\in\cL_j$. As there is no
collision, branch $i$ is exceptional for $j$. Suppose that $x_i\in X_j$, and let $S\in\A_j$ with
$C_i\subseteq S\subseteq C_i\cup R_i\cup\Delta_{jx_i}(R_i)$ be the row provided by the absence of
\ref{it:nc-f4}. The vertex $x_i$ lies neither in $C_i$ nor in $R_i$ nor in $\Delta_{jx_i}(R_i)$,
so $x_i\notin S$. Likewise $e_i\notin S$, since $e_i\notin\Delta_{jx_i}(R_i)$ by the absence of
\ref{it:nc-f4}. The core vertices in $S$ are those of $C_i$ and possibly $y_i$, a neighbor of
$c_i$; they induce a subtree of $T$. A free vertex $z\in S$ lies in
$R_i\cup\Delta_{jx_i}(R_i)\subseteq R_i\cup\Delta_j(R_i)$, so it is blocked at branch $i$, and its
neighbor $e_{o(z)}$ lies in $C_i\subseteq S$. The other vertices of $S$ lie in $H\setminus F$,
and their neighbor $c_1$ lies in $S$. So $T[S]$ is connected (\cref{fig:nc-witness}), and
\cref{eq:nc-zero} gives $v_j(T)=0$, a contradiction. Hence $x_i\notin X_j$, and by
\cref{lem:nc-support}\ref{it:nc-inactive} and $f_j\le1$,
\[
  g_j(\{x_i\})=2^{4k}\Exp\bigl[f_j(Z)\ind_{\{Z\cap B=B\setminus\{x_i\}\}}\bigr]
  \le2^{4k}\Prob[Z\in\A_j,\ x_i\notin Z]\le2^{4k}\nu\le\tau,
\]
where $Z$ is a uniformly random subset of $F$.
\end{proof}

Only the failures \ref{it:nc-f3} and \ref{it:nc-f4} need the full strength of
\cref{eq:nc-target}: both probability bounds are $O(rL^7/n^3)$. For \ref{it:nc-f4}, our bounds
allow $O(rkL^4/n^2)$ exceptional pairs on average, and a single repair fails with probability
$O(L^2/n)$. This is the source of the bound in \cref{thm:nc-layer}.

\subsection{\texorpdfstring{Repairing a random set}{Repairing a random set}}\label{sec:nc-repair}

Let $G$ and $\cB$ be as in \cref{lem:nc-repair}, let $\beta=|\cB|/\binom{|G|}s\ge\gamma$, and let
$m_0=s+da+a$. The parameters satisfy
\begin{equation}\label{eq:nc-repair-numbers}
  2(da+a)\le s,\qquad\frac Kd\le\frac\rho{16},\qquad(n+1)\,2^{-K}\le\frac{\gamma\rho}{16},
\end{equation}
since $da\le404n/10^6$, $K/d\le2.1\cdot10^{10}L^2/n$ and $2^{-K}\le n^{-6000}$. Call an $a$-subset
$C$ of $G$ a \emph{request}. The proof has two steps. First we find a family of $m_0$-subsets $U$
of $G$, of density at least $\beta/2$, each of which serves almost all requests: for most requests
$C$, some row of $\cB$ lies between $C$ and $U\cup C$. Then we show that a $\frac78$-random set
is, with high probability, within $K$ vertices of a member of this family, and the map $\Delta$
adds the missing vertices.

For $U\in\binom G{m_0}$ let $\beta_U$ be the fraction of $s$-subsets of $U$ that belong to $\cB$,
and let $\epsilon(U)$ be the probability that no $S\in\cB$ satisfies $C\subseteq S\subseteq U\cup C$,
for a uniformly random request $C$.

\begin{lemma}[Most requests can be served \leanverified]\label{lem:nc-requests}
For a uniformly random $U\in\binom G{m_0}$, we have $\Exp[\beta_U\,\epsilon(U)]\le\beta K/d+2^{-K}$.
\end{lemma}

\begin{proof}
Choose $U$ uniformly in $\binom G{m_0}$, then $S$ uniformly in $\binom Us$, and an independent
uniformly random request $C$. Let $\mathrm{Fail}(S,U,C)$ be the event that $S\in\cB$ but no
$S'\in\cB$ satisfies $C\subseteq S'\subseteq U\cup C$. Given $U$, the row $S$ belongs to $\cB$
with probability $\beta_U$, independently of $C$, so $\Exp[\beta_U\epsilon(U)]=\Prob[\mathrm{Fail}]$.
The law of the triple $(S,U,C)$ is invariant under permutations of $G$. It therefore suffices to
fix an arbitrary possible value of the triple, which we still denote by $(S,U,C)$, and to show that
$\Prob[\mathrm{Fail}(\psi(S,U,C))]\le\beta K/d+2^{-K}$ for a uniformly random permutation $\psi$
of $G$.

Let $t=|C\setminus S|\le a$. Since $|S\setminus C|\ge s-a\ge da$,
$|U\setminus(S\cup C)|\ge m_0-s-a=da$ and $dt\le da$, there are disjoint $t$-sets
$Q^0_1,\ldots,Q^0_d\subseteq S\setminus C$ and $Q^1_1,\ldots,Q^1_d\subseteq U\setminus(S\cup C)$.
For $b\in\{0,1\}^d$ let $S_b$ be obtained from $S$ by exchanging $Q^0_h$ with $Q^1_h$ for every
$h$ with $b_h=1$, so that $S_b\subseteq U$ contains $Q^{b_h}_h$ for all $h$. For $i\in[d]$ let
$C_{b,i}=(C\cap S)\cup Q_i^{1-b_i}$. Then
\begin{equation}\label{eq:nc-swap}
  C_{b,i}\subseteq S_{b'}\subseteq U\cup C\qquad\text{whenever }b'_i\ne b_i .
\end{equation}
There is a permutation $\phi_{b,i}$ of $G$ that maps $S$ to $S_b$, $C$ to $C_{b,i}$ and $U\cup C$
to itself: first exchange $C\setminus S$ with $Q^1_i$, and then exchange $Q^0_h$ with $Q^1_h$ for
every $h$ with $b_h=1$.

Fix a permutation $\psi$ of $G$, let $\cQ=\{b:\psi(S_b)\in\cB\}$, and call a coordinate $i$
\emph{fixed} if all $b\in\cQ$ have the same $i$th coordinate. If the event
$\mathrm{Fail}(\psi\phi_{b,i}(S,U,C))$ occurs, then $b\in\cQ$ and $i$ is fixed: otherwise some
$b'\in\cQ$ has $b'_i\ne b_i$, and by \cref{eq:nc-swap} the row $\psi(S_{b'})\in\cB$ lies between
$\psi(C_{b,i})$ and $\psi(U\cup C)$. For uniformly random $b$ and $i$, the probability that
$b\in\cQ$ and $i$ is fixed is at most $|\cQ|2^{-d}K/d$ if fewer than $K$ coordinates are fixed,
and at most $2^{-K}$ otherwise, since then $|\cQ|\le2^{d-K}$. Now let $\psi$ be uniformly random.
For fixed $b$ and $i$, the permutation $\psi\phi_{b,i}$ is uniformly random, so
$\psi\phi_{b,i}(S,U,C)$ has the same law as $\psi(S,U,C)$. Moreover $\Exp[|\cQ|]2^{-d}=\beta$, as
every $\psi(S_b)$ is a uniformly random $s$-subset of $G$. Averaging over $\psi$, $b$ and $i$
proves the claim.
\end{proof}

The second step uses the following inequality for random sets of two different densities.

\begin{lemma}[Two rates \leanverified]\label{lem:nc-two-rates}
Let $\cG$ be a nonempty family of subsets of a finite set $\Omega$, let
$\operatorname{dist}(R)=\min_{U\in\cG}|U\setminus R|$ for $R\subseteq\Omega$, and let
$0\le p\le\frac34$. Then
\[
  \mu_p(\operatorname{dist}=0)\cdot\Exp_{7/8}\bigl[2^{\operatorname{dist}(R)}\bigr]\le1,
\]
where $\Exp_{7/8}$ refers to a $\frac78$-random subset $R$ of $\Omega$.
\end{lemma}

\begin{proof}
We show more generally that $\mu_p(h\le1)\,\Exp_{7/8}[h]\le1$ for every function
$h\colon2^\Omega\to[0,\infty)$ with $h(R\cup\{z\})\le h(R)\le2h(R\cup\{z\})$ for all $R$ and $z$.
For $h=2^{\operatorname{dist}}$ this is the claim, since adding a vertex to $R$ decreases
$\operatorname{dist}(R)$ by at most one and never increases it. We use induction on $|\Omega|$; for
$\Omega=\varnothing$ the function $h$ is a constant $c$, and $\ind_{\{c\le1\}}c\le1$. Otherwise fix
$z\in\Omega$ and let $R'$ be a random subset of $\Omega\setminus\{z\}$. Let $\alpha_0$ and
$\alpha_1$ be the probabilities of $h(R')\le1$ and of $h(R'\cup\{z\})\le1$ when $R'$ is
$p$-random, and let $\lambda_0$ and $\lambda_1$ be the expectations of $h(R')$ and of
$h(R'\cup\{z\})$ when $R'$ is $\frac78$-random. The functions $R'\mapsto h(R')$ and
$R'\mapsto h(R'\cup\{z\})$ satisfy the hypothesis, so $\alpha_0\lambda_0\le1$ and
$\alpha_1\lambda_1\le1$ by induction. Moreover $\alpha_0\le\alpha_1$ and $\lambda_0\le2\lambda_1$.
The left-hand side of the claim equals
$\bigl((1-p)\alpha_0+p\alpha_1\bigr)\cdot\frac18(\lambda_0+7\lambda_1)$. With the four section
values held fixed, increasing the mixing weight $p$ to $\frac34$ can only increase this product,
and the result is $\frac1{32}(\alpha_0\lambda_0+21\alpha_1\lambda_1+3u+7v)$ with
$u=\alpha_1\lambda_0$ and $v=\alpha_0\lambda_1$. Here $u\le2\alpha_1\lambda_1\le2$,
$v\le\alpha_1\lambda_1\le1$ and $uv=\alpha_0\lambda_0\alpha_1\lambda_1\le1$. This implies
$3u+7v\le10$: for $u\le1$ it is clear, and for $1<u\le2$ it follows from $v\le1/u$ and
$(u-1)(3u-7)\le0$. So the product is at most $\frac{1+21+10}{32}=1$.
\end{proof}

\begin{proof}[Proof of \cref{lem:nc-repair}]
Call $U\in\binom G{m_0}$ \emph{good} if $\epsilon(U)\le\rho/4$, and let $\cG$ be the family of
good sets. By \cref{lem:nc-requests,eq:nc-repair-numbers}, $\Exp[\beta_U\epsilon(U)]\le\beta\rho/8$
for a uniformly random $U\in\binom G{m_0}$. As $\Exp\beta_U=\beta$ and $\beta_U\le1$,
\[
  \Prob[U\text{ is good}]\ \ge\ \Exp\bigl[\beta_U\ind_{\{U\text{ good}\}}\bigr]
  \ \ge\ \beta-\frac4\rho\,\Exp[\beta_U\epsilon(U)]\ \ge\ \frac\beta2 .
\]
In particular $\cG$ is nonempty. For $R\subseteq[n]$ let
$\operatorname{dist}(R)=\min_{U\in\cG}|U\setminus R|$; it depends only on $R\cap G$. Let $g=|G|$
and $p=m_0/g$, so that $p\le\frac34$ by \cref{eq:nc-repair-numbers} and $g\ge2s$. For a
$p$-random subset of $G$, the size $m_0$ is a most likely value of $\Bin(g,p)$, so it has
probability at least $1/(g+1)$. Conditional on having size $m_0$, the subset is uniform in
$\binom G{m_0}$, so it is good with probability at least $\beta/2$. Hence
$\mu_p(\operatorname{dist}=0)\ge\beta/(2(g+1))$, and \cref{lem:nc-two-rates} gives
\[
  \Prob\bigl[\operatorname{dist}(R)>K\bigr]\le2^{-K-1}\,\Exp\bigl[2^{\operatorname{dist}(R)}\bigr]
  \le\frac{2^{-K}(g+1)}\beta\le\frac\rho{16}
\]
for a $\frac78$-random subset $R$ of $[n]$, by \cref{eq:nc-repair-numbers}. If
$\operatorname{dist}(R)\le K$, choose a good set $U=U(R)$ with
$|U\setminus R|=\operatorname{dist}(R)$ and let $\Delta(R)=(U\setminus R)\cap\bigcup\cB$;
otherwise let $\Delta(R)=\varnothing$. Then $|\Delta(R)|\le K$, and $\Delta(R)$ depends only on $R$.
If $\operatorname{dist}(R)\le K$ and some $S\in\cB$ satisfies $C\subseteq S\subseteq U\cup C$, then
also $S\subseteq C\cup R\cup\Delta(R)$. For each such $R$, the independent request $C$ fails with
probability at most $\rho/4$, because $U(R)$ is good. Altogether, the map fails with probability at
most $\rho/16+\rho/4\le\rho/2$.
\end{proof}

\section{The double-broom bound and rectangle covering}\label{sec:broom}

We now turn to the independent proof of \cref{thm:main}, which we recall for convenience.

\begin{restated}{thm:main}[Double-broom bound \leanverified]
For every $n\ge2^{20}$, every extended formulation of $P_{\ST}(K_n)$ has at least
\[
  \Bigl\lfloor\frac1{25}\binom n2\Bigl(\Bigl\lfloor\tfrac14\log_2n\Bigr\rfloor-3\Bigr)\Bigr\rfloor
\]
inequalities. In particular,
$\xc(P_{\ST}(K_n))\ge\bigl(\tfrac1{200}-o(1)\bigr)\,n^2\log_2n$.
\end{restated}

\paragraph{Outline.}
In a nutshell, the argument for \cref{thm:main} works as follows. The witness consists of
\emph{double brooms}:
two hubs $a$ and $b$ are joined through a middle vertex $t$, and every other vertex is a leaf of
one of the two hubs. Every vertex other than $a$, $b$ and $t$ independently becomes a leaf
of $a$ with probability $\frac12$, a leaf of $b$ that belongs to the row with probability $p$, or a
leaf of $b$ outside the row. The row $S$ consists of the two hubs and the leaves of $b$ that belong
to it, and the resulting entry has slack exactly one (\cref{fig:planted}). We do this for the
dyadic densities $p=2^{-j}$ between $n^{-1/4}$ and $\frac1{16}$, with weight $\binom n2$ at
every scale; since there are $\Theta(\log n)$ scales, the total mass is $\Theta(n^2\log n)$.

The main work is to show that every rectangle of the slack matrix without zero entries captures
only a bounded amount of this mass (\cref{thm:cap}). A rectangle that contains a planted entry
must avoid every row that is connected in the planted tree, and there are three kinds of such
rows: rows through the spine $a$--$t$--$b$, and rows inside the star of either hub
(\cref{fig:zeros}). We first separate the two stars using Harris' inequality: the two tests
are evaluated on two independent copies of the set of leaves of $a$, which yields two independent
\emph{grounds}. On the large ground, which consists of all vertices that are not leaves of $a$, the
rows of the rectangle that contain $b$ and lie in the large ground force \emph{implications}: all
of them contain $a$, and none of them contains $t$.
If $b$ implies a second label as well, this label must lie in the row, which costs a factor $2p$.
Otherwise the factor comes from the small ground: the rows that pass the test on the side of $a$
form an intersecting family, and an Erd\H{o}s--Ko--Rado-type inequality for cross-intersecting
families shows that at most one second hub can have a dense link. In both cases the
probability of a capture is at most of order $p\,e(1-2p)^{e-1}/n^2$, where $e$ is the number of
vertices of the large ground that the rows through $b$ avoid. A fixed rectangle can make this large
at essentially one scale only, and the sum over the dyadic scales telescopes (\cref{fig:levels}). The few remaining
\emph{exceptional} hubs are controlled by a matching argument: a random row is unlikely to
respect many disjoint implications.

\subsection{Tools}\label{sec:tools}

A family is \emph{increasing} if it is closed under supersets and \emph{decreasing} if it is
closed under subsets. The first tool is Harris' inequality for product measures.

\begin{lemma}[Harris' inequality {\citep{Harris1960,Kleitman1966}} \leanverifiedfor{biased product measures}]\label{lem:harris}
Let $\nu$ be a product probability measure on the subsets of a finite set. If $\cP$ is
increasing and $\cQ$ is decreasing, then $\nu(\cP\cap\cQ)\le\nu(\cP)\,\nu(\cQ)$.
\end{lemma}

The formal proof needs this lemma only for product measures under which every element is
included independently with the same probability, which is the case used in \cref{lem:decouple};
there it is derived from the FKG inequality \citep{FortuinKasteleynGinibre1971}.

Two families $\cP,\cQ\subseteq2^\Omega$ are \emph{cross-intersecting} if $P\cap Q\ne\emptyset$ for
all $P\in\cP$ and $Q\in\cQ$. The second tool is a biased version, with a slightly weaker constant
($q^2$ would be sharp), of the cross-intersecting Erd\H{o}s--Ko--Rado theorem
\citep{Pyber1986,MatsumotoTokushige1989}. The proof is the spectral argument of
\citet{Friedgut2008}; the formalization uses an induction on $|\Omega|$ instead.

\begin{lemma}[Cross-intersecting families \leanverified]\label{lem:cross}
Let $0<q\le\frac12$ and let $\cP,\cQ\subseteq2^\Omega$ be cross-intersecting. Then
\[
  \mu_q(\cP)\,\mu_q(\cQ)\le\Bigl(\frac q{1-q}\Bigr)^2 .
\]
\end{lemma}

\begin{proof}
Let $r\defeq q/(1-q)\le1$. Let $\bm x$ be $q$-random and, given $\bm x$, let $\bm y$ contain
each element of $\Omega\setminus\bm x$ independently with probability $r$ and no element of
$\bm x$. Then $\bm x\cap\bm y=\emptyset$, and $\bm y$ is $q$-random since $(1-q)r=q$. Hence
$\Exp[f(\bm x)g(\bm y)]=0$ for the indicator functions $f$ of $\cP$ and $g$ of $\cQ$.

For $i\in\Omega$ let $\chi_i(z)\defeq(\ind[i\in z]-q)/\sqrt{q(1-q)}$, and
$\chi_I\defeq\prod_{i\in I}\chi_i$ for $I\subseteq\Omega$. The functions $\chi_I$ form an
orthonormal basis of the functions on $2^\Omega$ with respect to $\mu_q$. The pairs
$(\ind[i\in\bm x],\ind[i\in\bm y])$, $i\in\Omega$, are independent, with
$\Exp[\chi_i(\bm x)]=\Exp[\chi_i(\bm y)]=0$ and
$\Exp[\chi_i(\bm x)\chi_i(\bm y)]=(0-q^2)/(q(1-q))=-r$. Therefore
$\Exp[\chi_I(\bm x)\chi_J(\bm y)]$ equals $(-r)^{|I|}$ if $I=J$ and $0$ otherwise. Writing
$f=\sum_I\hat f(I)\chi_I$ and $g=\sum_I\hat g(I)\chi_I$, with $\hat f(\emptyset)=\mu_q(\cP)\eqdef\alpha$
and $\hat g(\emptyset)=\mu_q(\cQ)\eqdef\beta$, we obtain
\[
  0=\sum_I(-r)^{|I|}\hat f(I)\hat g(I)\ \ge\ \alpha\beta-r\sum_{I\ne\emptyset}|\hat f(I)\hat g(I)|
  \ \ge\ \alpha\beta-r\sqrt{\alpha(1-\alpha)\,\beta(1-\beta)},
\]
by the Cauchy--Schwarz inequality and $\sum_{I\ne\emptyset}\hat f(I)^2=\alpha-\alpha^2$. Thus
$\alpha\beta\le r^2(1-\alpha)(1-\beta)\le r^2$.
\end{proof}

The third tool is the reason why a fixed rectangle cannot be effective at many scales at once;
see \cref{fig:levels}.

\begin{lemma}[Telescoping \leanverified]\label{lem:telescoping}
For every integer $e\ge1$ and every $y\in[0,1]$,
\[
  e\,y(1-y)^{e-1}\le2\Bigl(\bigl(1-\tfrac y2\bigr)^e-(1-y)^e\Bigr).
\]
Consequently $\sum_{i\ge0}e\,2^{-i}(1-2^{-i})^{e-1}\le2$.
\end{lemma}

\begin{proof}
$(1-\frac y2)^e-(1-y)^e=\frac y2\sum_{i=0}^{e-1}(1-\frac y2)^i(1-y)^{e-1-i}\ge\frac y2\,e\,(1-y)^{e-1}$.
For the sum, apply this to $y=2^{-i}$ and telescope.
\end{proof}

Finally we record some elementary facts about binomial random variables.

\begin{lemma}[Binomial moments \leanverified]\label{lem:binomial}
Let $Z\sim\Bin(N,\gamma)$ with $0<\gamma\le1$, and $s\in\R$. Then $\Exp[s^Z]=(1-\gamma+\gamma s)^N$
and
\begin{align*}
  \Exp\Bigl[\frac1{(Z+1)(Z+2)}\Bigr]&\le\frac1{(N+1)(N+2)\,\gamma^2},\\
  \Exp\Bigl[\frac1{(Z+1)(Z+2)(Z+3)}\Bigr]&\le\frac1{(N+1)(N+2)(N+3)\,\gamma^3} .
\end{align*}
\end{lemma}

\begin{proof}
The first identity is the binomial theorem. For the second,
$\binom Nk\frac1{(k+1)(k+2)}=\binom{N+2}{k+2}\frac1{(N+1)(N+2)}$, so the expectation is
$\frac1{(N+1)(N+2)\gamma^2}\sum_k\binom{N+2}{k+2}\gamma^{k+2}(1-\gamma)^{N-k}$, and the sum is at
most $1$. The third is analogous.
\end{proof}

The formal proof of \cref{thm:cap} does not use this lemma: it counts the outcomes of the
experiments directly instead of averaging over the sizes of the random grounds. The lemma is
formalized separately.

We will also use that $z(1-y)^{z-1}\le\frac1{2y}$ for all integers $z\ge1$ and $0<y\le\frac14$,
which follows from $z(1-y)^{z}\le z\exp(-yz)\le\frac1{\mathrm e\,y}$ and $\mathrm e(1-y)\ge2$,
where $\mathrm e$ is Euler's number.

\subsection{The witness: double brooms}\label{sec:witness}

\begin{definition}[Double broom]
Let $a,b,t\in[n]$ be distinct and let $[n]\setminus\{a,b,t\}=P'\,\dot\cup\,Q'$. The
\emph{double broom} $T$ with \emph{spine} $a$--$t$--$b$ and \emph{sides} $P=\{a\}\cup P'$ and
$Q=\{b\}\cup Q'$ is the spanning tree with edges $at$, $tb$, $au$ for $u\in P'$ and $bu$ for
$u\in Q'$.
\end{definition}

Double brooms have diameter at most four. The rows that are connected in a double broom are
easily described.

\begin{lemma}[Zeros of a double broom \leanverified]\label{lem:broom-zeros}
Let $T$ be a double broom with spine $a$--$t$--$b$ and sides $P,Q$, and let $A\in\cS_n$. If
$\{a,b,t\}\subseteq A$, or $a\in A\subseteq P\cup\{t\}$, or $b\in A\subseteq Q\cup\{t\}$, then
$M_n(A,T)=0$.
\end{lemma}

\begin{proof}
In each case $T[A]$ is connected: every vertex of $A$ other than $a$, $b$ and $t$ is a leaf whose
hub lies in $A$, the vertex $t$ is adjacent to both hubs, and in the first case the two hubs are
joined through $t$.
\end{proof}

\begin{figure}[ht]
\centering
\begin{tikzpicture}[scale=0.92]
  \begin{scope}
    \draw[zero] (-1.7,-0.5) -- (0,1.85) -- (1.7,-0.5) -- cycle;
    \smallbroom
    \node[font=\small] at (0,-1.55) {(i) $\{a,b,t\}\subseteq A$};
  \end{scope}
  \begin{scope}[xshift=5.4cm]
    \draw[zero] (-2.45,1.0) -- (0.45,1.65) -- (0.3,0.7) -- (-0.45,-0.55) -- (-2.45,-0.55) -- cycle;
    \smallbroom
    \node[font=\small] at (0,-1.55) {(ii) $a\in A\subseteq P\cup\{t\}$};
  \end{scope}
  \begin{scope}[xshift=10.8cm]
    \draw[zero] (2.45,1.0) -- (-0.45,1.65) -- (-0.3,0.7) -- (0.45,-0.55) -- (2.45,-0.55) -- cycle;
    \smallbroom
    \node[font=\small] at (0,-1.55) {(iii) $b\in A\subseteq Q\cup\{t\}$};
  \end{scope}
\end{tikzpicture}
\caption{The three kinds of rows $A$ that are connected in a double broom
(\cref{lem:broom-zeros}). A positive rectangle that contains the planted entry has no such row
of the planted tree; this is the event $\Capt$ of \cref{sec:cap}.}
\label{fig:zeros}
\end{figure}
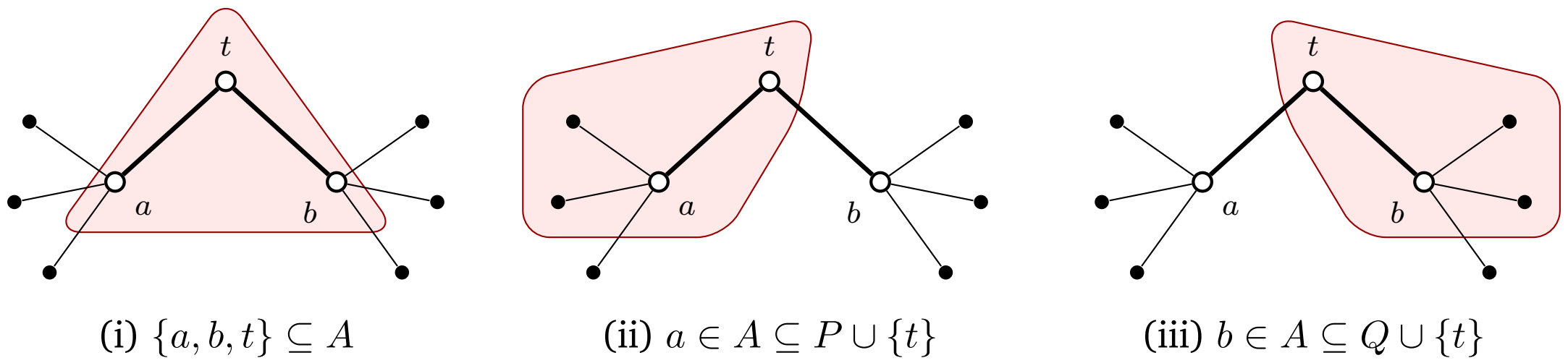

The converse holds as well, but we will not need it; \cref{fig:zeros} shows the three cases. We
now define the weighted witness.

\begin{definition}[Planted experiment]\label{def:planted}
Let $0<p\le\frac1{16}$. In the experiment $\PiO$, choose an ordered triple $(a,b,t)$ of distinct
vertices uniformly at random, and give every other vertex $v$ independently a label
\[
  \lP\ \text{with probability }\tfrac12,\qquad \lS\ \text{with probability }p,\qquad
  \lQ\ \text{with probability }\tfrac12-p .
\]
Let $P'$, $S'$ and $Q'$ be the sets of vertices with label $\lP$, with label $\lS$, and with label
$\lS$ or $\lQ$, respectively. The \emph{planted entry} is $(S,T)$ with the row $S=\{a,b\}\cup S'$
and the double broom $T$ with spine $a$--$t$--$b$ and sides $\{a\}\cup P'$, $\{b\}\cup Q'$; see
\cref{fig:planted}.
\end{definition}

\begin{figure}[ht]
\centering
\begin{tikzpicture}[every label/.style={font=\small}]
  \draw[rounded corners=10pt,draw=black!55] (-2.15,-1.95) rectangle (4.45,2.2);
  \node[font=\small] at (4.15,1.9) {$X$};
  \draw[rowS] (-1.95,-1.8) rectangle (2.1,0.62);
  \node[darkblue,font=\small] at (-1.55,-1.5) {$S$};
  \node[hub,label=above:{$t$}] (t) at (0,1.35) {};
  \node[hub,label={[label distance=1pt]above:{$a$}}] (a) at (-1.5,0) {};
  \node[hub,label={[label distance=1pt]above:{$b$}}] (b) at (1.5,0) {};
  \draw[spine] (a) -- (t) -- (b);
  \foreach \x/\y in {-3.3/0.9, -3.55/0, -3.3/-0.9, -2.85/-1.6}
    {\node[vtx] (u) at (\x,\y) {}; \draw (a) -- (u);}
  \foreach \x/\y in {0.45/-1.3, 1.15/-1.4, 1.8/-1.35}
    {\node[vtx] (u) at (\x,\y) {}; \draw[very thick,darkblue] (b) -- (u);}
  \foreach \x/\y in {2.75/-1.3, 3.45/-0.7, 3.65/0.2, 3.35/1.0}
    {\node[vtx] (u) at (\x,\y) {}; \draw (b) -- (u);}
  \node[font=\small,anchor=east] at (-3.85,0) {label $\lP$: prob.\ $\tfrac12$};
  \node[font=\small,anchor=west] at (4.65,0.2) {label $\lQ$: prob.\ $\tfrac12-p$};
  \node[font=\small,darkblue] at (1.15,-2.25) {label $\lS$: prob.\ $p$};
\end{tikzpicture}
\caption{A planted entry $(S,T)$ of the experiment $\PiO$. Vertices with label $\lP$ are leaves of
$a$; all other vertices are leaves of $b$, and those with label $\lS$ form the row $S$ (dashed)
together with the two hubs. Hence $T[S]$ consists of the isolated vertex $a$ and a star at $b$
(thick), and $M_n(S,T)=1$. The large ground $X$ consists of all vertices without label $\lP$;
apart from the forced vertices $a,b,t$ it is a uniformly random set, at every level.}
\label{fig:planted}
\end{figure}
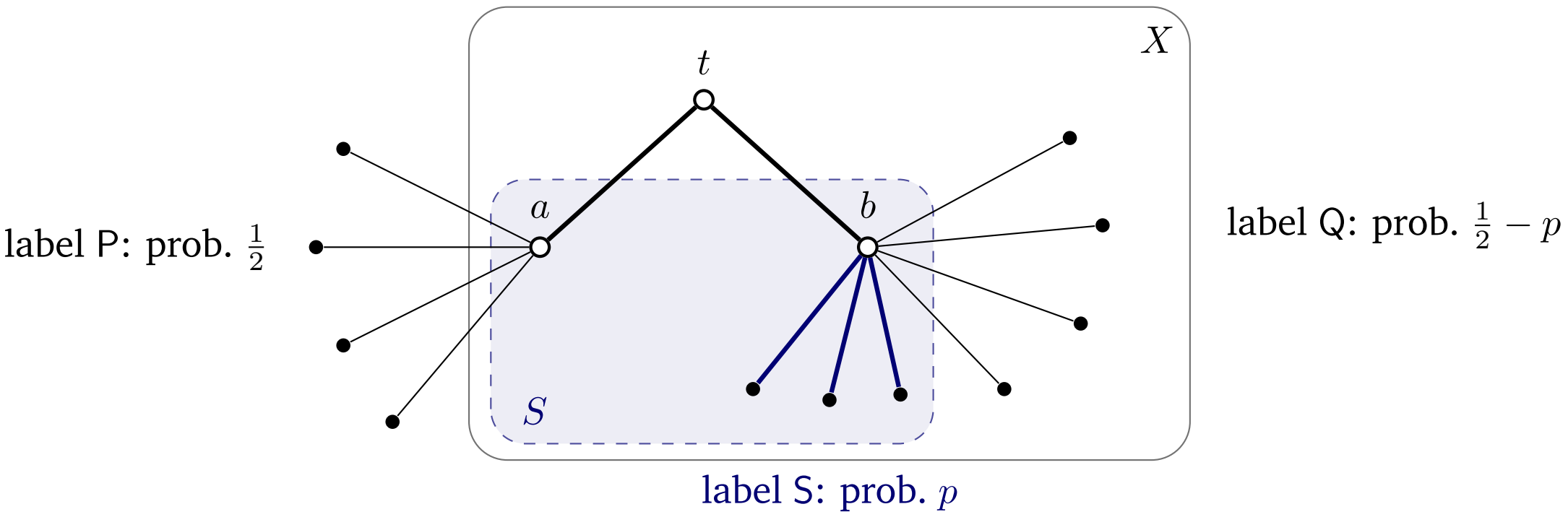

\begin{lemma}[Planted slack \leanverified]\label{lem:planted}
Every planted entry satisfies $M_n(S,T)=1$, and $2\le|S|\le n-1$.
\end{lemma}

\begin{proof}
In $T[S]$ the vertex $b$ is adjacent to the vertices of $S'$, which are leaves of $b$, while
$a$ has no neighbor in $S$, as its neighbors are $t\notin S$ and the leaves in $P'$, which are
disjoint from $S$. Hence $T[S]$ has $|S|-2$ edges and two components. The bounds on $|S|$ hold
since $a,b\in S\not\ni t$.
\end{proof}

Throughout we write
\[
  p'\defeq2p,\qquad X\defeq[n]\setminus P'=\{a,b,t\}\cup Q',\qquad x\defeq|X| ,
\]
and we call $X$ the \emph{large ground}. The label $\lP$ has probability $\frac12$, and a vertex
without label $\lP$ has label $\lS$ with probability $p/\frac12=p'$. Hence:

\begin{lemma}[Law of the large ground \leanverified]\label{lem:ground-law}
In $\PiO$, the set $X\setminus\{a,b,t\}$ is a uniformly random subset of $[n]\setminus\{a,b,t\}$.
In particular, the joint law of $(X,a,b,t)$ is the same for all $p$; given $X$, the triple
$(a,b,t)$ is uniform among the ordered triples of distinct elements of $X$; and $x-3$ has the
distribution $\Bin(n-3,\frac12)$. Given $(X,a,b,t)$, the set $S'$ is a $p'$-random subset of
$X\setminus\{a,b,t\}$.
\end{lemma}

This is the key property of the witness: the large ground has the same law at every scale, and
only the density of the row inside it changes.

\paragraph{Levels and weights.} Let $p_j\defeq2^{-j}$ and
\[
  \cJ\defeq\{4,5,\dots,j_1\},\qquad j_1\defeq\bigl\lfloor\tfrac14\log_2n\bigr\rfloor ,
\]
so that $n^{-1/4}\le p_j\le\frac1{16}$ for $j\in\cJ$. We call the elements of $\cJ$
\emph{levels}. The witness is the weighting
\[
  \mu\defeq\binom n2\sum_{j\in\cJ}\Pi_{p_j},
\]
i.e.\ the entry $(S,T)$ receives $\binom n2\sum_{j\in\cJ}\Pi_{p_j}[(S,T)\text{ is planted}]$. By
\cref{lem:planted} it is supported on $\supp M_n$, and its total mass is
$\mu(\supp M_n)=\binom n2\,|\cJ|=\binom n2(j_1-3)$.

\subsection{\texorpdfstring{The uniform cap and the proof of \cref{thm:main}}{The uniform cap and the proof of the double-broom bound}}\label{sec:cap}\label{sec:cover-proof}

The heart of the argument is the following uniform cap.

\begin{theorem}[Uniform cap \leanverified]\label{thm:cap}
For every $n\ge2^{20}$ and every positive rectangle $\A\times\cB$ of $M_n$ we have
$\mu(\A\times\cB)<25$.
\end{theorem}

For comparison, the rectangles whose rows are all sets that contain two fixed vertices and
avoid a fixed set, and whose columns are all trees in which none of these rows is connected,
capture mass up to $1/\ln2\approx1.44$ as $n\to\infty$, so the constant $25$ is within a
factor $20$ of the truth for this witness.

We will combine \cref{lem:xc-rank} with the following elementary weighted bound.

\begin{lemma}[Weighted rectangle bound \leanverified]\label{lem:weighted}
Let $\mu$ be a nonnegative weighting of the entries of a nonnegative matrix $M$ with
$\mu(R)\le C$ for every positive rectangle $R$. Then every covering of the support of $M$ by
positive rectangles uses at least $\mu(\supp M)/C$ rectangles. In particular, the nonnegative
rank of $M$ is at least $\mu(\supp M)/C$.
\end{lemma}

\begin{proof}
If $R_1,\dots,R_N$ cover $\supp M$, then $\mu(\supp M)\le\sum_{\ell}\mu(R_\ell)\le NC$.
\end{proof}

\Cref{lem:weighted} is the dual form of the fractional rectangle covering number: the largest
value of $\mu(\supp M)$ over weightings with $\mu(R)\le1$ for all positive rectangles $R$ equals
the minimum total weight of a fractional covering of the support by positive rectangles, by
linear programming duality. Thus the weighted argument for \cref{thm:main} gives a
lower bound on the fractional rectangle covering number.

We first derive \cref{thm:main} from \cref{thm:cap}; \crefrange{sec:decouple}{sec:conclusion}
prove \cref{thm:cap}.

\begin{proof}[Proof of \cref{thm:main}]
Let $n\ge2^{20}$. The affine functions $h_S(y)=|S|-1-y(E(S))$ of the subtour inequalities satisfy
$h_S(\chi^T)=M_n(S,T)\ge0$ for all spanning trees $T$, and $K_n$ has two distinct spanning trees.
By \cref{lem:xc-rank}, \cref{lem:weighted} and \cref{thm:cap},
\[
  \xc(P_{\ST}(K_n))\ \ge\ \rankp(M_n)\ \ge\ \frac{\mu(\supp M_n)}{25}
  \ =\ \frac1{25}\binom n2\Bigl(\Bigl\lfloor\tfrac14\log_2n\Bigr\rfloor-3\Bigr),
\]
and \cref{thm:main} follows since $\xc(P_{\ST}(K_n))$ is an integer.
\end{proof}

\begin{corollary}[Nonnegative rank and rectangle covers \leanverifiedfor{rank lower bound}]\label{cor:covering}
For $n\ge2^{20}$, the nonnegative rank of $M_n$, and of the slack matrix of Edmonds' description,
is at least $\frac1{25}\binom n2\bigl(\lfloor\frac14\log_2n\rfloor-3\bigr)$. The rectangle covering
number and the fractional rectangle covering number of $\supp M_n$ are $\Theta(n^2\log n)$.
\end{corollary}

\begin{proof}
The lower bounds follow from \cref{lem:weighted,thm:cap}, as $M_n$ is a submatrix of the slack
matrix of Edmonds' description and the nonnegative rank of a submatrix is at most that of the
matrix. The upper bound on the rectangle covering number is the result of
\citet{KhoshkhahTheis2018}, and the fractional covering number is at most the covering
number. The formalization covers the lower bound on the nonnegative rank of the full slack matrix
with subtour and nonnegativity rows.
\end{proof}

A refinement of the double-broom argument in the Lemmata entry
\citep{PelleritiPokuttaXc2026} gives the leading term of the fractional covering number:
$(1+o(1))\binom n2\ln n$. The same entry shows that even if one keeps only the rows
of size $\lfloor n^\alpha\rfloor$ and the columns indexed by trees of radius at most two,
the \emph{integral} covering number is at least $(\alpha/2-o(1))n^2\ln n$ for every
fixed $0<\alpha<1$. These refinements are not needed for the near-cubic proof in
\cref{sec:nc}.

We fix $n\ge2^{20}$ and a positive rectangle $\A\times\cB$ until the end of \cref{sec:conclusion}.
Since no row of $\A$ is connected in a tree of $\cB$, a planted entry $(S,T)\in\A\times\cB$ avoids
all zeros described in \cref{lem:broom-zeros}. Hence
$\mu(\A\times\cB)\le\binom n2\sum_{j\in\cJ}\Pi_{p_j}[\Capt]$, where $\Capt$ is the event that
\begin{enumerate}[label=(Z\arabic*),start=0]
\item\label{it:z0} $S\in\A$,
\item\label{it:z1} no $A\in\A$ contains $\{a,b,t\}$,
\item\label{it:z2} no $A\in\A$ satisfies $a\in A\subseteq\{a,t\}\cup P'$, and
\item\label{it:z3} no $A\in\A$ satisfies $b\in A\subseteq X\setminus\{a\}$.
\end{enumerate}
(Note that $Q\cup\{t\}=X\setminus\{a\}$.) We have to bound the sum of these probabilities over the
levels. The proof has five steps: we decouple the two sides of the planted tree
(\cref{sec:decouple}), derive the implications that the rows of $\A$ force on the large ground
(\cref{sec:large}) and the intersecting structure on the small ground (\cref{sec:small}), bound
the captures with a regular second hub, which is the main term (\cref{sec:regular}), and finally
the captures with an exceptional second hub, which are negligible (\cref{sec:exceptional}). Until
\cref{sec:conclusion} we fix a level and write $p=p_j$.

\subsection{Decoupling}\label{sec:decouple}

Given the row and the spine, the event \ref{it:z2} is decreasing and the event \ref{it:z3} is
increasing in the set $P'$ of leaves of $a$. This allows us to evaluate the two events on two
independent copies of $P'$.

\begin{definition}[Two-ground experiment]\label{def:two-ground}
In the experiment $\PiT$, choose $(a,b,t)$ as before. Every other vertex independently belongs
to $S'$ with probability $p$; otherwise it is put into $P'_1$ with probability
$\bar\theta\defeq\frac1{2(1-p)}$ and, independently, into $P'_2$ with probability $\bar\theta$. Let
$S\defeq\{a,b\}\cup S'$ and
\[
  G\defeq\{b,t\}\cup S'\cup P'_1,\qquad X\defeq[n]\setminus P'_2,\qquad U\defeq G\cap X,\qquad
  u\defeq|U| .
\]
Let $\CaptT$ be the event that \ref{it:z0}, \ref{it:z1}, \ref{it:z2} with $P'_1$ in place of $P'$, and
\ref{it:z3} hold. Finally let
\[
  q\defeq\frac{p}{p+(1-p)\bar\theta(1-\bar\theta)}=\frac{4p(1-p)}{1+2p-4p^2},\qquad
  \rho\defeq2\bigl(p+(1-p)\bar\theta(1-\bar\theta)\bigr),\qquad\text{so that } q\rho=p' .
\]
\end{definition}

\begin{figure}[ht]
\centering
\begin{tikzpicture}[scale=1.25,every node/.style={font=\small}]
  \draw[thick] (-1.3,0) ellipse (2.8 and 1.75);
  \draw[thick] (1.3,0) ellipse (2.8 and 1.75);
  \node at (-3.9,1.45) {$G$};
  \node at (3.9,1.45) {$X$};
  \draw[fill=darkblue!8,draw=darkblue!70] (0,-0.5) ellipse (0.9 and 0.62);
  \draw[forbidden] plot[smooth cycle] coordinates
    {(3.3,0.85) (2.9,1.2) (0,1.32) (-2.9,1.0) (-3.4,0.5) (-2.9,0.05) (-0.9,0.2) (0,0.6) (2.6,0.42)};
  \draw[forbidden] plot[smooth cycle] coordinates
    {(0.05,-0.2) (0.6,-0.12) (2.4,-0.2) (3.55,0.05) (3.5,-0.55) (2.5,-1.0) (0.5,-0.8) (0.05,-0.62)};
  \node[vtx,label={[font=\scriptsize,label distance=-1pt]above right:$a$}] at (2.9,0.82) {};
  \node[vtx,label={[font=\scriptsize,label distance=-2pt]below right:$b$}] at (0.3,-0.42) {};
  \node[vtx,label={[font=\scriptsize,label distance=-1pt]above:$t$}] at (0,0.88) {};
  \foreach \x/\y in {-0.4/-0.62, -0.1/-0.25}
    {\node[vtx,darkblue] at (\x,\y) {};}
  \foreach \x/\y in {-3.0/0.5, -2.6/-0.7, -0.95/0.58, 2.5/-0.6, 3.2/-0.15, -1.6/-0.9, 1.3/1.05}
    {\node[vtx] at (\x,\y) {};}
  \node[red!65!black,anchor=south] at (-2.0,1.75) {forbidden by (Z2)};
  \node[red!65!black,anchor=north] at (2.6,-1.72) {forbidden by (Z3)};
  \draw[->,thin] (-1.5,-2.35) node[below] {$Y=S\setminus\{a\}$} -- (-0.45,-0.98);
  \draw[->,thin] (1.0,-2.35) node[below] {$U=G\cap X$} -- (0.55,-1.25);
\end{tikzpicture}
\caption{The two grounds of the experiment $\PiT$. The small ground $G$ consists of $b$, $t$, the
marked vertices and one copy of the leaves of $a$; the large ground $X$ consists of all vertices
outside the other copy. The first hub $a$ lies in $X\setminus G$, and the rest $Y$ of the row lies
in $U=G\cap X$. A capture requires that $\A$ has no row through $a$ inside
$\{a\}\cup(G\setminus Y)$ (condition \ref{it:z2}) and no row through $b$ inside $X\setminus\{a\}$
(condition \ref{it:z3}); the dashed curves indicate such forbidden rows. Given the two grounds,
$b$ and $t$ are uniform in $U$, and the other vertices of $U$ are marked independently with
probability $q$ (\cref{lem:laws}).}
\label{fig:grounds}
\end{figure}
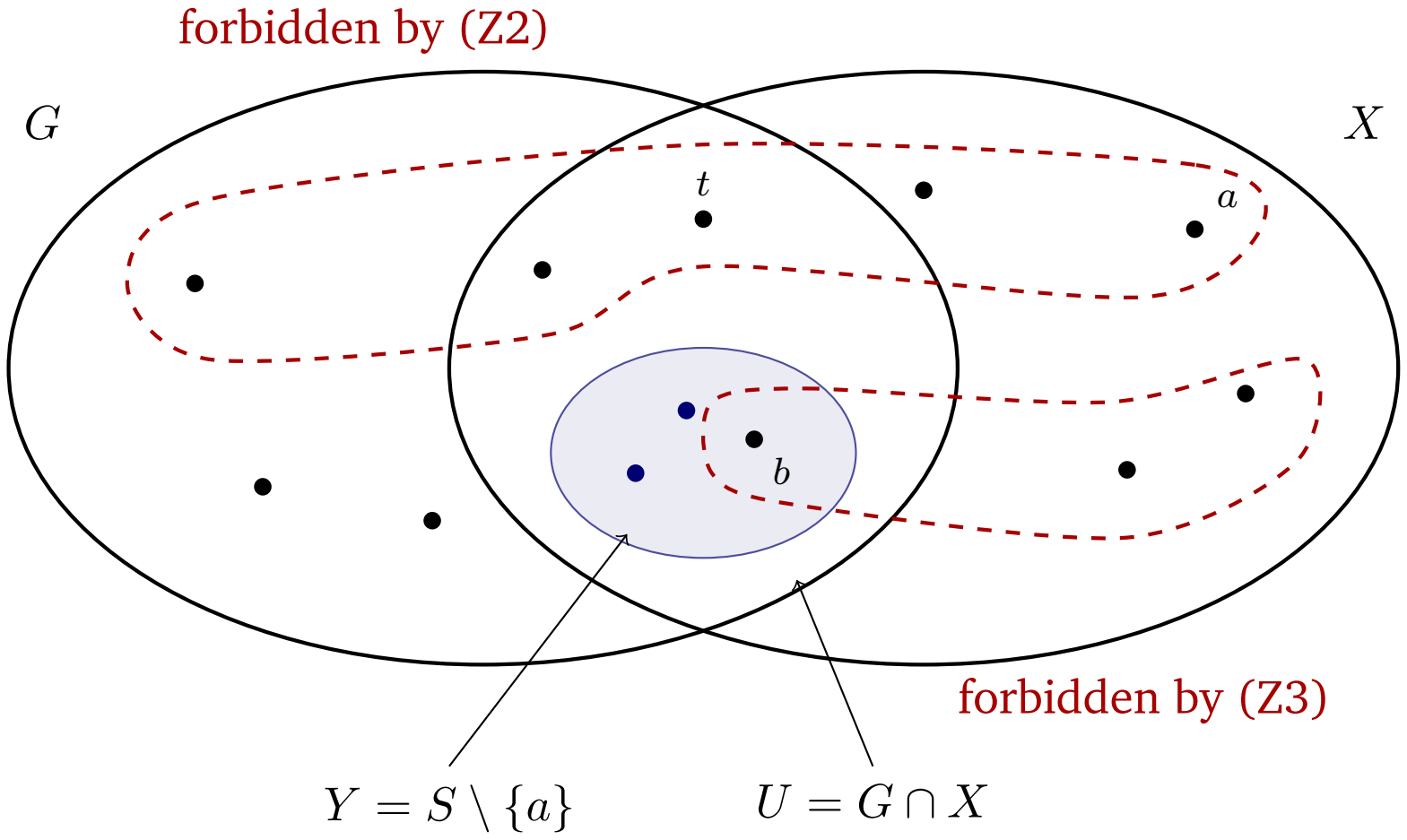

For $0<p\le\frac1{16}$ one checks that $3p\le q\le4p\le\frac14$ and $\rho\ge\frac12$.
By \cref{lem:laws} below, $\rho$ is the probability that a vertex of $X\setminus\{a,b,t\}$
lies in $U$, and $q$ is the conditional probability that a vertex of $U\setminus\{b,t\}$ belongs to
the row. Note that
$a\in X\setminus G$, that $S\cup\{t\}\subseteq X$, and that $\{a,t\}\cup P'_1=\{a\}\cup(G\setminus Y)$
for $Y\defeq S\setminus\{a\}=\{b\}\cup S'$. We call $G$ the \emph{small ground}; see
\cref{fig:grounds}.

\begin{lemma}[Decoupling \leanverified]\label{lem:decouple}
$\PiO[\Capt]\le\PiT[\CaptT]$.
\end{lemma}

\begin{proof}
Condition on $(a,b,t,S')$ in $\PiO$. Then \ref{it:z0} and \ref{it:z1} are determined, and the labels
of the remaining vertices are independent, each being $\lP$ with probability
$\frac12/(1-p)=\bar\theta$. As a function of $P'$, the event \ref{it:z2} is decreasing and the event
\ref{it:z3} is increasing, since $X=[n]\setminus P'$. By \cref{lem:harris}, their joint conditional
probability is at most the product of their conditional probabilities, which is the conditional
probability of $\CaptT$ in $\PiT$.
\end{proof}

The two grounds need not describe a tree together, but all conditional laws are explicit.

\begin{lemma}[Conditional laws \leanverified]\label{lem:laws}
In $\PiT$ the following hold.
\begin{enumerate}[label=(\roman*)]
\item\label{law1} $(X,a,b,t,S')$ has the same law as in $\PiO$; in particular
  \cref{lem:ground-law} applies.
\item\label{law2} Given $(X,a,b,t)$, each vertex of $X\setminus\{a,b,t\}$ lies in $U$
  independently with probability $\rho$; thus $u-2\sim\Bin(x-3,\rho)$.
\item\label{law3} Given $(a,G,X)$, the vertex $b$ is uniform on $U$; given also $b$, the vertex
  $t$ is uniform on $U\setminus\{b\}$; and given $(a,b,t,G,X)$, the set $S'$ is a
  $q$-random subset of $U\setminus\{b,t\}$.
\end{enumerate}
\end{lemma}

\begin{proof}
A vertex $v\notin\{a,b,t\}$ lies in $P'_2$ with probability $(1-p)\bar\theta=\frac12$, which gives
\ref{law1}. It lies in $X$ and in $U$ exactly if it is in $S'$ or in $P'_1\setminus P'_2$, which
has probability $p+(1-p)\bar\theta(1-\bar\theta)=\rho/2$; this gives \ref{law2}. For \ref{law3},
the outcome is determined by $(a,b,t,S',G,X)$, and for fixed $(G,X)$ its probability is
$\frac1{n(n-1)(n-2)}$ times a factor that depends only on $(G,X)$ times
$\bigl(p/((1-p)\bar\theta(1-\bar\theta))\bigr)^{|S'|}=(q/(1-q))^{|S'|}$. The admissible outcomes are
those with $b\ne t$ in $U$ and $S'\subseteq U\setminus\{b,t\}$.
\end{proof}

\subsection{Implications on the large ground}\label{sec:large}

\begin{figure}[ht]
\centering
\begin{tikzpicture}[every node/.style={font=\small}]
  \draw[thick,rounded corners=12pt] (-0.3,-0.45) rectangle (7.6,3.4);
  \node at (7.2,3.05) {$X$};
  \begin{scope}[fill opacity=0.35]
    \fill[darkblue!25] (3.0,2.05) ellipse [x radius=1.75,y radius=0.85,rotate=12];
    \fill[darkblue!25] (3.1,1.05) ellipse [x radius=1.7,y radius=0.8,rotate=-12];
    \fill[darkblue!25] (2.1,1.55) ellipse [x radius=0.95,y radius=1.4];
  \end{scope}
  \draw[darkblue!70] (3.0,2.05) ellipse [x radius=1.75,y radius=0.85,rotate=12];
  \draw[darkblue!70] (3.1,1.05) ellipse [x radius=1.7,y radius=0.8,rotate=-12];
  \draw[darkblue!70] (2.1,1.55) ellipse [x radius=0.95,y radius=1.4];
  \node[vtx,label={[font=\scriptsize]left:$b$}] at (1.95,1.55) {};
  \node[vtx,label={[font=\scriptsize]right:$a$}] at (2.6,1.55) {};
  \foreach \x/\y in {4.2/2.35, 4.35/0.8, 1.65/2.6, 3.4/1.9}
    {\node[vtx] at (\x,\y) {};}
  \node[vtx,label={[font=\scriptsize]right:$t$}] at (6.4,0.55) {};
  \foreach \x/\y in {6.8/2.5, 0.35/0.15, 5.6/1.6}
    {\node[vtx] at (\x,\y) {};}
  \draw[<-,thin] (2.4,1.45) -- (1.7,-0.75) node[below] {$D_b(X)\ni a$};
  \draw[<-,thin] (6.3,0.45) -- (5.6,-0.75) node[below] {$E_b(X)\ni t$};
\end{tikzpicture}
\caption{Implications on the large ground. The shaded sets are the rows of $\A$ through $b$ inside
$X$, one of which is the planted row $S$. Their common elements other than $b$ form $D_b(X)$,
which must contain the first hub $a$; the vertices of $X$ in none of them form $E_b(X)$, which
must contain $t$ (\cref{lem:large}). Both sets depend only on $X$ and $b$, not on the level.}
\label{fig:implications}
\end{figure}
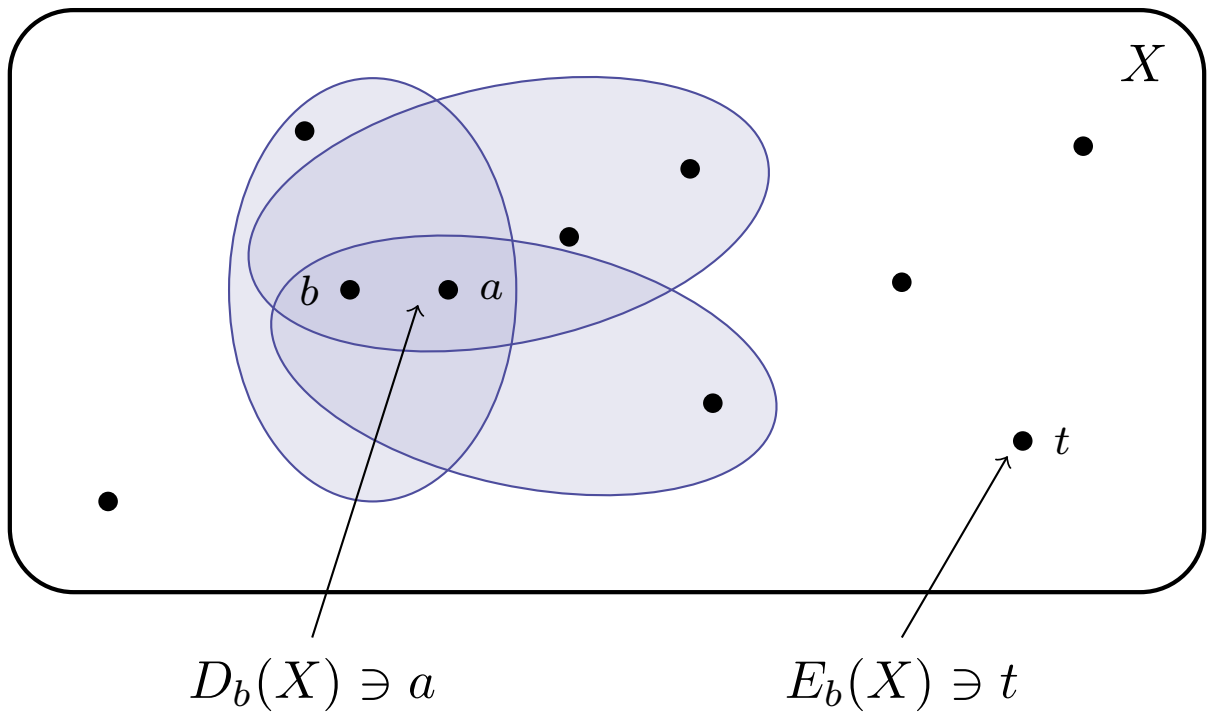

The rows of $\A$ that contain a vertex $v$ and lie inside a set $W\subseteq[n]$ force two sets of
vertices: those that lie in all of these rows, and those of $W$ that lie in none of them. For
$v\in W$ let $\cR_v(W)\defeq\{A\in\A:v\in A\subseteq W\}$ and, if this family is nonempty,
\[
  D_v(W)\defeq\bigcap\cR_v(W)\setminus\{v\},\qquad E_v(W)\defeq W\setminus\bigcup\cR_v(W);
\]
if $\cR_v(W)=\emptyset$ let $D_v(W)\defeq\emptyset$ and $E_v(W)\defeq W$. We think of $v\to w$ for
$w\in D_v(W)$ as an \emph{implication}: a row of $\A$ inside $W$ that contains $v$ also contains
$w$; see \cref{fig:implications}. We only need these sets for the large ground $W=X$. The sets
$D_v(X)$ and $E_v(X)$ depend on $X$ and $v$ only; by \cref{lem:laws}\ref{law1} their law does not
depend on the level.

\begin{lemma}[Large ground \leanverified]\label{lem:large}
On $\CaptT$ we have $a\in D_b(X)\subseteq S$, $t\in E_b(X)$, and $S\cap E_b(X)=\emptyset$. Moreover
$D_v(X)\subseteq S$ for every $v\in S$.
\end{lemma}

\begin{proof}
By \ref{it:z0}, $S\in\cR_v(X)$ for all $v\in S$; this gives the last assertion, $D_b(X)\subseteq S$
and $S\cap E_b(X)=\emptyset$. Every $A\in\cR_b(X)$ contains $a$ by \ref{it:z3}, and hence does not
contain $t$ by \ref{it:z1}.
\end{proof}

\subsection{Links on the small ground}\label{sec:small}

On the small ground, the conditions \ref{it:z0} and \ref{it:z2} involve the row only through
its rest $Y=S\setminus\{a\}$, since $\{a,t\}\cup P'_1=\{a\}\cup(G\setminus Y)$. We therefore fix
$(a,G,X)$ and collect the possible rests that pass both tests:
\[
  \cG_a\defeq\bigl\{Y\subseteq U:\ Y\cup\{a\}\in\A\text{ and no }A\in\A\text{ satisfies }
  a\in A\subseteq\{a\}\cup(G\setminus Y)\bigr\}.
\]
On $\CaptT$ we have $S\setminus\{a\}\in\cG_a$, by \ref{it:z0} and \ref{it:z2}. The family $\cG_a$ is
intersecting: if $Y,Y'\in\cG_a$ were disjoint, then $A=Y'\cup\{a\}\in\A$ would satisfy
$a\in A\subseteq\{a\}\cup(G\setminus Y)$. For $b\in U$ define
\[
  N_b\defeq U\setminus\bigl(\{b\}\cup E_b(X)\bigr),\qquad
  \cL_b\defeq\{L\subseteq N_b:\ L\cup\{b\}\in\cG_a\},\qquad
  \delta_b\defeq\mu_q^{N_b}(\cL_b).
\]
The family $\cL_b$ is the \emph{link} of $b$ in $\cG_a$, restricted to the sets that avoid
$E_b(X)$, and $\delta_b=\delta_b(a,G,X)$ is its density. Its role is the following: if the second
hub is $b$, the middle vertex $t$ lies in $E_b(X)$ and $S'$ avoids $E_b(X)$, then $S'$ is a
$q$-random subset of $N_b$ by \cref{lem:laws}\ref{law3}, so $\delta_b$ is the conditional
probability that the rest of the row passes the tests \ref{it:z0} and \ref{it:z2}. The links of an
intersecting family are sparse, except for at most one vertex.

\begin{lemma}[At most one dense link \leanverified]\label{lem:links}
For fixed $(a,G,X)$, at most one $b\in U$ satisfies $\delta_b>3q$.
\end{lemma}

\begin{proof}
Let $b\ne b'$ in $U$, and let $\cP\defeq\{L\in\cL_b:b'\notin L\}$ and
$\cQ\defeq\{L\in\cL_{b'}:b\notin L\}$. For $L\in\cP$ and $L'\in\cQ$ the sets $L\cup\{b\}$ and
$L'\cup\{b'\}$ belong to $\cG_a$, hence intersect, and a common element is neither $b$ nor $b'$.
So $L\cap L'\ne\emptyset$, and the common element lies in
$\Omega\defeq(N_b\setminus\{b'\})\cap(N_{b'}\setminus\{b\})$. Thus the traces
$\{L\cap\Omega:L\in\cP\}$ and $\{L'\cap\Omega:L'\in\cQ\}$ are cross-intersecting families on
$\Omega$. Projecting a product measure can only increase the measure of a family, so
$\mu_q^{N_b\setminus\{b'\}}(\cP)$ is at most the $\mu_q^\Omega$-measure of the first trace, and
likewise for $\cQ$. By \cref{lem:cross} the product of these two measures is at most
$(q/(1-q))^2$. Finally $\delta_b\le\mu_q^{N_b\setminus\{b'\}}(\cP)+q$, because a
$q$-random subset of $N_b$ contains $b'$ with probability at most $q$. Therefore
$(\delta_b-q)(\delta_{b'}-q)\le(q/(1-q))^2$ whenever both factors are positive, and
$\delta_b,\delta_{b'}>3q$ is impossible because $q/(1-q)<2q$.
\end{proof}

\subsection{Regular hubs}\label{sec:regular}

In an outcome of $\PiT$ we call the second hub $b$ \emph{regular} if $|D_b(X)|\ge2$, or if
$D_b(X)=\{a\}$ and $\delta_b(a,G,X)\le3q$, and \emph{exceptional} if $D_b(X)=\{a\}$ and
$\delta_b(a,G,X)>3q$. On $\CaptT$ the set $D_b(X)$ contains $a$ by \cref{lem:large}, so in every
capture the second hub is either regular or exceptional.
Thus $b$ is regular if it implies a second label besides $a$, or if its link is sparse; in both
cases a factor of order $p$ is gained, once on the large and once on the small ground.

\begin{proposition}[Regular hubs \leanverified]\label{prop:regular}
With $e\defeq|E_b(X)|$,
\begin{equation}\label{eq:regular-bound}
  \PiT\bigl[\CaptT\text{ and }b\text{ is regular}\bigm|X,b\bigr]\ \le\
  \frac{6\,p'\,e\,(1-p')^{e-1}}{(x-1)(x-2)} .
\end{equation}
Consequently $\sum_{j\in\cJ}\Pi^{\scriptscriptstyle(2)}_{p_j}\bigl[\CaptT\text{ and }b\text{ is
regular}\bigr]\le\dfrac{48}{(n-1)(n-2)}$.
\end{proposition}

\begin{proof}
Condition on $(X,b)$ and write $d\defeq|D_b(X)|$. By \cref{lem:laws}\ref{law1} and
\cref{lem:ground-law}, $a$ is uniform on $X\setminus\{b\}$, then $t$ is uniform on
$X\setminus\{a,b\}$, and then $S'$ is $p'$-random on $X\setminus\{a,b,t\}$. By \cref{lem:large},
$\CaptT$ requires $a\in D_b(X)$, which has probability $d/(x-1)$, and $t\in E_b(X)$, which then has
probability $e/(x-2)$.

\emph{Case $d\ge2$.} By \cref{lem:large}, $\CaptT$ also requires that $S'$ contains the $d-1$
elements of $D_b(X)\setminus\{a\}$ and none of the $e-1$ elements of $E_b(X)\setminus\{t\}$. These
sets are disjoint, so this has probability $p'^{\,d-1}(1-p')^{e-1}$. Altogether the probability is
at most
\[
  \frac d{x-1}\cdot\frac e{x-2}\cdot p'^{\,d-1}(1-p')^{e-1}\ \le\ \frac{2p'\,e\,(1-p')^{e-1}}{(x-1)(x-2)},
\]
since $d\,p'^{\,d-2}\le2$ for $d\ge2$ and $p'\le\frac12$.

\emph{Case $d=1$.} Now $a$ is the unique element of $D_b(X)$. Condition on $(a,b,t,G,X)$ with
$t\in E_b(X)$, and let $\bar e\defeq|E_b(X)\cap U|$. By \cref{lem:laws}\ref{law3}, $S'$ is
$q$-random on $U\setminus\{b,t\}$. The event $\CaptT$ requires $S'\cap E_b(X)=\emptyset$, which
has probability $(1-q)^{\bar e-1}$, and $S'\cup\{b\}\in\cG_a$, which then has conditional
probability $\delta_b$. If $b$ is regular, the product is at most $3q(1-q)^{\bar e-1}$. Next we
average over $G$: by \cref{lem:laws}\ref{law2}, each of the $e-1$ elements of
$E_b(X)\setminus\{t\}$ lies in $U$ independently with probability $\rho$, so by
\cref{lem:binomial}
\[
  \Exp\bigl[(1-q)^{\bar e-1}\bigm|X,a,b,t\bigr]=(1-\rho q)^{e-1}=(1-p')^{e-1}.
\]
Altogether the probability is at most
$\frac1{x-1}\cdot\frac e{x-2}\cdot3q(1-p')^{e-1}\le\frac{6p'e(1-p')^{e-1}}{(x-1)(x-2)}$, as
$3q\le12p=6p'$.

For the second claim, recall that the law of $(X,b)$ and the number $e$ do not depend on the level,
and that $p'=2^{1-j}$ for $p=p_j$. By \cref{lem:telescoping},
$\sum_{j\in\cJ}p'e(1-p')^{e-1}\le2$, so the sum over the levels of \eqref{eq:regular-bound} is at
most $12/((x-1)(x-2))$. Since $x-3\sim\Bin(n-3,\frac12)$, \cref{lem:binomial} gives
$\Exp[1/((x-1)(x-2))]\le4/((n-2)(n-1))$.
\end{proof}

\begin{figure}[ht]
\centering
\begin{tikzpicture}[every node/.style={font=\small}]
  \draw[->,thin] (0.4,0) -- (12.25,0) node[right] {$i$};
  \draw[->,thin] (0.4,0) -- (0.4,2.82);
  \draw[thin] (0.33,1.20) -- (0.47,1.20) node[left=3pt] {\scriptsize $0.2$};
  \draw[thin] (0.33,2.40) -- (0.47,2.40) node[left=3pt] {\scriptsize $0.4$};
  \draw[thin] (0.95,0.06) -- (0.95,-0.06) node[below] {\scriptsize $1$};
  \draw[thin] (1.90,0.06) -- (1.90,-0.06) node[below] {\scriptsize $2$};
  \draw[thin] (2.85,0.06) -- (2.85,-0.06) node[below] {\scriptsize $3$};
  \draw[thin] (3.80,0.06) -- (3.80,-0.06) node[below] {\scriptsize $4$};
  \draw[thin] (4.75,0.06) -- (4.75,-0.06) node[below] {\scriptsize $5$};
  \draw[thin] (5.70,0.06) -- (5.70,-0.06) node[below] {\scriptsize $6$};
  \draw[thin] (6.65,0.06) -- (6.65,-0.06) node[below] {\scriptsize $7$};
  \draw[thin] (7.60,0.06) -- (7.60,-0.06) node[below] {\scriptsize $8$};
  \draw[thin] (8.55,0.06) -- (8.55,-0.06) node[below] {\scriptsize $9$};
  \draw[thin] (9.50,0.06) -- (9.50,-0.06) node[below] {\scriptsize $10$};
  \draw[thin] (10.45,0.06) -- (10.45,-0.06) node[below] {\scriptsize $11$};
  \draw[thin] (11.40,0.06) -- (11.40,-0.06) node[below] {\scriptsize $12$};
  \draw[darkblue,thick] (0.95,0.188) -- (1.90,1.602) -- (2.85,2.356) -- (3.80,1.910) -- (4.75,1.201) -- (5.70,0.672) -- (6.65,0.355) -- (7.60,0.182) -- (8.55,0.092) -- (9.50,0.047) -- (10.45,0.023) -- (11.40,0.012);
  \fill[darkblue] (0.95,0.188) circle (1.4pt);
  \fill[darkblue] (1.90,1.602) circle (1.4pt);
  \fill[darkblue] (2.85,2.356) circle (1.4pt);
  \fill[darkblue] (3.80,1.910) circle (1.4pt);
  \fill[darkblue] (4.75,1.201) circle (1.4pt);
  \fill[darkblue] (5.70,0.672) circle (1.4pt);
  \fill[darkblue] (6.65,0.355) circle (1.4pt);
  \fill[darkblue] (7.60,0.182) circle (1.4pt);
  \fill[darkblue] (8.55,0.092) circle (1.4pt);
  \fill[darkblue] (9.50,0.047) circle (1.4pt);
  \fill[darkblue] (10.45,0.023) circle (1.4pt);
  \fill[darkblue] (11.40,0.012) circle (1.4pt);
  \node[darkblue,above] at (2.85,2.406) {$e=8$};
  \draw[red!65!black,thick] (0.95,0.000) -- (1.90,0.000) -- (2.85,0.011) -- (3.80,0.412) -- (4.75,1.624) -- (5.70,2.225) -- (6.65,1.830) -- (7.60,1.172) -- (8.55,0.663) -- (9.50,0.353) -- (10.45,0.182) -- (11.40,0.092);
  \fill[red!65!black] (0.95,0.000) circle (1.4pt);
  \fill[red!65!black] (1.90,0.000) circle (1.4pt);
  \fill[red!65!black] (2.85,0.011) circle (1.4pt);
  \fill[red!65!black] (3.80,0.412) circle (1.4pt);
  \fill[red!65!black] (4.75,1.624) circle (1.4pt);
  \fill[red!65!black] (5.70,2.225) circle (1.4pt);
  \fill[red!65!black] (6.65,1.830) circle (1.4pt);
  \fill[red!65!black] (7.60,1.172) circle (1.4pt);
  \fill[red!65!black] (8.55,0.663) circle (1.4pt);
  \fill[red!65!black] (9.50,0.353) circle (1.4pt);
  \fill[red!65!black] (10.45,0.182) circle (1.4pt);
  \fill[red!65!black] (11.40,0.092) circle (1.4pt);
  \node[red!65!black,above] at (5.70,2.275) {$e=64$};
  \draw[black!65,thick] (0.95,0.000) -- (1.90,0.000) -- (2.85,0.000) -- (3.80,0.000) -- (4.75,0.000) -- (5.70,0.015) -- (6.65,0.436) -- (7.60,1.624) -- (8.55,2.209) -- (9.50,1.821) -- (10.45,1.169) -- (11.40,0.662);
  \fill[black!65] (0.95,0.000) circle (1.4pt);
  \fill[black!65] (1.90,0.000) circle (1.4pt);
  \fill[black!65] (2.85,0.000) circle (1.4pt);
  \fill[black!65] (3.80,0.000) circle (1.4pt);
  \fill[black!65] (4.75,0.000) circle (1.4pt);
  \fill[black!65] (5.70,0.015) circle (1.4pt);
  \fill[black!65] (6.65,0.436) circle (1.4pt);
  \fill[black!65] (7.60,1.624) circle (1.4pt);
  \fill[black!65] (8.55,2.209) circle (1.4pt);
  \fill[black!65] (9.50,1.821) circle (1.4pt);
  \fill[black!65] (10.45,1.169) circle (1.4pt);
  \fill[black!65] (11.40,0.662) circle (1.4pt);
  \node[black!65,above] at (8.55,2.259) {$e=512$};
\end{tikzpicture}
\caption{The kernel $e\,y(1-y)^{e-1}$ of \cref{prop:regular} at the dyadic densities $y=2^{-i}$, for
three values of the number $e$ of avoided vertices. For each $e$ the kernel is of constant order
only for $y\approx1/e$, and its sum over all $i$ is at most $2$ by \cref{lem:telescoping}. A
rectangle is therefore effective at essentially one scale, while the witness spreads its mass
evenly over $\Theta(\log n)$ scales.}
\label{fig:levels}
\end{figure}
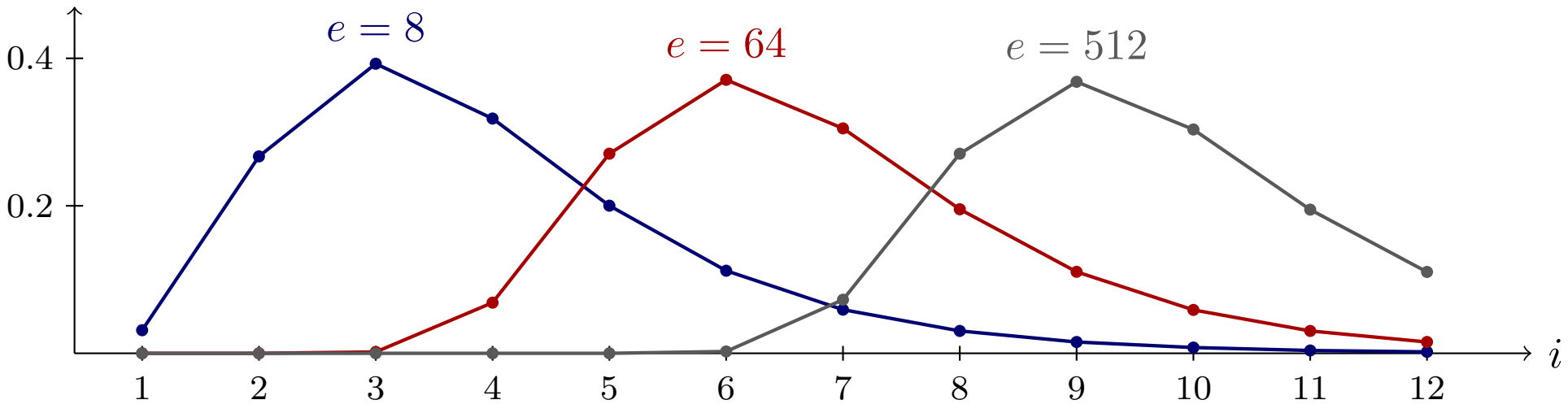

\Cref{prop:regular} is the heart of the proof. In the kernel $p'e(1-p')^{e-1}$, the number
$e=|E_b(X)|$ counts the vertices of the large ground that the rows of $\A$ through $b$ avoid. It
can be of constant order at a single level, namely when $p'\approx1/e$, but since $e$ is the same
at every level, its sum over the dyadic levels is bounded; see \cref{fig:levels}.

\subsection{Exceptional hubs}\label{sec:exceptional}

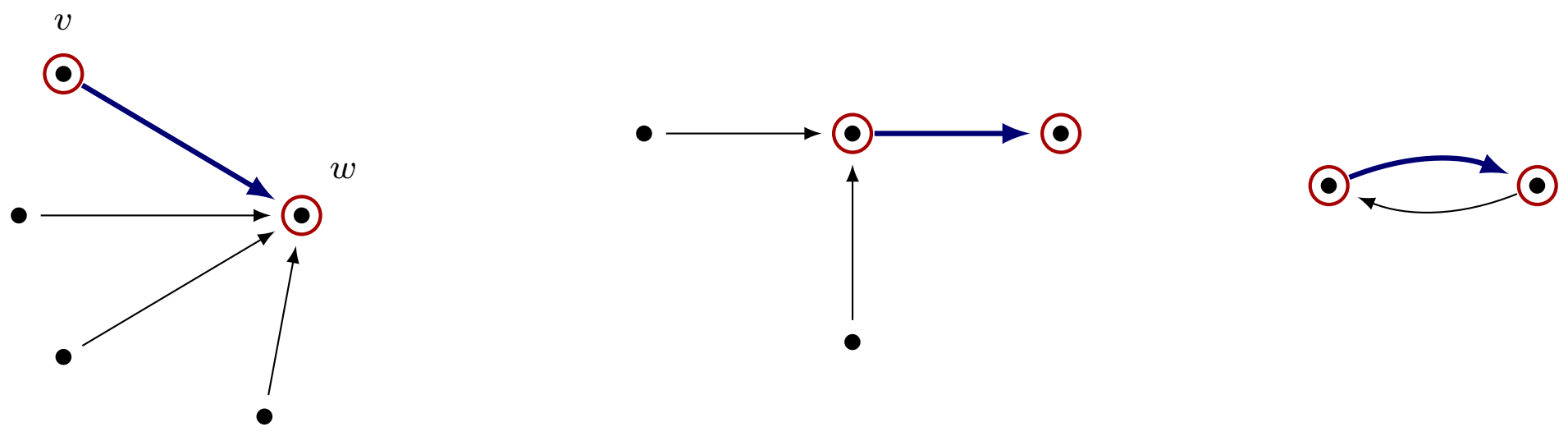
\begin{figure}[ht]
\centering
\begin{tikzpicture}[scale=1.2,every node/.style={font=\small},>=latex,
    imp/.style={->,shorten >=5pt,shorten <=3pt},
    mat/.style={->,very thick,darkblue,shorten >=5pt,shorten <=3pt}]
\node[vtx] (c1) at (0,0) {};
  \foreach \i/\x/\y in {1/-1.6/0.95, 2/-1.9/0.0, 3/-1.6/-0.95, 4/-0.25/-1.35}
    {\node[vtx] (s\i) at (\x,\y) {};}
  \draw[mat] (s1) -- (c1);
  \foreach \i in {2,3,4} {\draw[imp] (s\i) -- (c1);}
\node[vtx] (u1) at (2.3,0.55) {};
  \node[vtx] (u2) at (3.7,0.55) {};
  \node[vtx] (u3) at (5.1,0.55) {};
  \node[vtx] (u4) at (3.7,-0.85) {};
  \draw[imp] (u1) -- (u2);
  \draw[mat] (u2) -- (u3);
  \draw[imp] (u4) -- (u2);
\node[vtx] (w1) at (6.9,0.2) {};
  \node[vtx] (w2) at (8.3,0.2) {};
  \draw[mat] (w1) to[bend left=22] (w2);
  \draw[imp] (w2) to[bend left=22] (w1);
\foreach \v in {s1,c1,u2,u3,w1,w2} {\draw[red!65!black,thick] (\v) circle (3.6pt);}
  \node[font=\scriptsize] at (0.28,0.3) {$w$};
  \node[font=\scriptsize] at (-1.6,1.3) {$v$};
\end{tikzpicture}
\caption{The graph $H(X)$ of the implications with a single implied label: an arrow $v\to w$ means
$D_v(X)=\{w\}$. A maximum matching $M(X)$ is drawn thick, and the set $C(X)$ of its endpoints is
circled; every arrow has an endpoint in $C(X)$. A row inside $X$ must be closed under all arrows.
If $M(X)$ is large this is unlikely (\cref{lem:matching}); otherwise $C(X)$ is small, and an
exceptional pair of hubs must use one of its vertices.}
\label{fig:cover}
\end{figure}

It remains to bound the captures whose second hub $b$ is exceptional: $b$ implies only $a$, and
the link of $b$ is dense. Such hubs do occur; see \cref{sec:ingredients}. Let $H(X)$ be the graph on
$X$ whose edges are the pairs $\{v,w\}$ with $D_v(X)=\{w\}$. Let $M(X)$ be a maximum matching of
$H(X)$ and $C(X)$ the set of its endpoints; $C(X)$ covers all edges of $H(X)$, and
$|C(X)|=2|M(X)|$; see \cref{fig:cover}.

\begin{lemma}[Many implications are rarely respected \leanverified]\label{lem:matching}
We have
\[
  \PiT[\CaptT\mid X]\le\exp\bigl(-\tfrac78\,p'\,(|M(X)|-3)\bigr).
\]
\end{lemma}

\begin{proof}
Condition on $(X,a,b,t)$. At least $|M(X)|-3$ edges of $M(X)$ avoid $\{a,b,t\}$. Orient each of
them as $v\to w$ with $D_v(X)=\{w\}$. By \cref{lem:large}, $\CaptT$ requires that not ($v\in S'$
and $w\notin S'$). For a single edge this fails with probability $p'(1-p')\ge\frac78p'$, and the
edges are disjoint, hence independent.
\end{proof}

\begin{proposition}[Exceptional hubs \leanverified]\label{prop:exceptional}
We have
\[
  \PiT\bigl[\CaptT\text{ and }b\text{ is exceptional}\bigr]\ \le\ n^{-7}+\frac{75\ln n}{p^2\,n(n-1)(n-2)} .
\]
\end{proposition}

\begin{proof}
Let $m^\star\defeq3+8\ln n/p'$. If $|M(X)|\ge m^\star$, then $\PiT[\CaptT\mid X]\le n^{-7}$ by
\cref{lem:matching}. So assume $|M(X)|<m^\star$, i.e.\ $|C(X)|<2m^\star$. If $b$ is exceptional,
then $\{a,b\}$ is an edge of $H(X)$, so $b\in C(X)$ or $a\in C(X)$.

\emph{Case $b\in C(X)$.} Given $X$, this has probability $|C(X)|/x$. As in the proof of
\cref{prop:regular}, $\CaptT$ and $D_b(X)=\{a\}$ then have conditional probability at most
$\frac1{x-1}\cdot\frac e{x-2}(1-p')^{e-1}\le\frac1{2p'(x-1)(x-2)}$. The contribution of this case
is therefore at most
$\Exp\bigl[\frac{m^\star}{p'x(x-1)(x-2)}\bigr]\le\frac{8m^\star}{p'\,n(n-1)(n-2)}$ by
\cref{lem:binomial}.

\emph{Case $a\in C(X)$.} Condition on $(a,G,X)$. By \cref{lem:links} at most one $b\in U$ is
exceptional, and by \cref{lem:laws}\ref{law3} the hub $b$ equals it with probability at most
$1/u$. As before, $\CaptT$ then requires $t\in E_b(X)\cap U$ and $S'\cap E_b(X)=\emptyset$, which
has probability $\frac{\bar e}{u-1}(1-q)^{\bar e-1}\le\frac1{2q(u-1)}$. So the contribution of this
case is at most $\Exp\bigl[\ind[a\in C(X)]\cdot\frac1{2q\,u(u-1)}\bigr]$. Given $(X,a)$ we have
$u-2\sim\Bin(x-3,\rho)$ with $\rho\ge\frac12$, so
$\Exp[1/(u(u-1))\mid X,a]\le4/((x-1)(x-2))$ by \cref{lem:binomial}; and given $X$, the vertex $a$
lies in $C(X)$ with probability $|C(X)|/x<2m^\star/x$. Hence the contribution is at most
$\Exp\bigl[\frac{4m^\star}{q\,x(x-1)(x-2)}\bigr]\le\frac{32m^\star}{q\,n(n-1)(n-2)}$.

Finally $q\ge3p$ and $m^\star\le5\ln n/p$, so
$\bigl(\frac8{p'}+\frac{32}q\bigr)m^\star\le\frac{15}p\cdot\frac{5\ln n}p$.
\end{proof}

\subsection{Proof of the uniform cap}\label{sec:conclusion}

\begin{proof}[Proof of \cref{thm:cap}]
By \cref{lem:decouple}, \cref{prop:regular} and \cref{prop:exceptional},
\[
  \sum_{j\in\cJ}\Pi_{p_j}[\Capt]\ \le\ \frac{48}{(n-1)(n-2)}+|\cJ|\,n^{-7}
  +\frac{75\ln n}{n(n-1)(n-2)}\sum_{j\in\cJ}4^{\,j} .
\]
Here $\sum_{j\le j_1}4^j\le\frac43\,4^{j_1}\le\frac43\sqrt n$. Multiplying by $\binom n2$ gives
\[
  \mu(\A\times\cB)\ \le\ \frac{24\,n}{n-2}+\frac{50\,\sqrt n\,\ln n}{n-2}+\frac{|\cJ|}{2n^5}\ <\ 25
\]
for $n\ge2^{20}$: the three terms are at most $24.001$, $0.68$ and $10^{-29}$.
\end{proof}

\subsection{\texorpdfstring{The ingredients of the double-broom proof}{The ingredients of the double-broom proof}}\label{sec:ingredients}

Both sides of the planted tree are needed in \cref{thm:cap}. Take the rows through a fixed
vertex $a_0$ that avoid a fixed set $D$ of about $n^{1/4}$ vertices: if \ref{it:z2} is dropped
from the capture event, they capture mass of order $n^{1/4}$ (first hub $a_0$, middle vertex in
$D$). Take the rows through a fixed vertex $v_0$ that avoid a fixed vertex $z$: if \ref{it:z3}
is dropped, they capture mass of order $n$ (any first hub, middle vertex $z$). The exceptional
hubs of \cref{sec:exceptional} are not an artifact either. For $m$ disjoint pairs $\{a_i,b_i\}$,
the rows that contain exactly one of the pairs and no other vertex of the pairs form the row set
of a positive rectangle. Its planted entries whose two hubs form one of the pairs have
exceptional hubs, with $D_b(X)=\{a\}$ and $\delta_b=1$, and their mass at a level with
$p\approx1/m$ is of order $m^2/n=1/(np^2)$. Hence a uniform cap fails for levels with
$p=o(n^{-1/2})$, and the lower end $n^{-1/4}$ of our levels cannot be moved below $n^{-1/2}$.
In the double-broom proof one must sum over the scales for a fixed rectangle, since
a single level can contribute a constant.

\section{\texorpdfstring{Limits of covering bounds and open questions}{Limits of covering bounds and open questions}}\label{sec:limits}

\Cref{cor:covering} shows that the logarithmic factor in the covering of
\citet{KhoshkhahTheis2018} is necessary, but neither the integral nor the fractional
rectangle covering number of $M_n$ can give more than $O(n^2\log n)$. The same is true for the
self-scaled bound $\tau_+$ of \citet{FawziParrilo2016}, which takes the magnitudes of the entries
into account. Recall that $\tau_+(M)$ is the least total weight $\sum_kw_k$ of a decomposition
$M=\sum_kw_k\,u_kv_k^\top$ with weights $w_k\ge0$ and nonnegative rank-one matrices $u_kv_k^\top\le M$
\citep{FawziParrilo2016}.

\begin{proposition}[The self-scaled bound \leanverified]\label{prop:tau}
For $n\ge2$ we have $\tau_+(M_n)\le n(n-1)H_{n-2}$, where $H_k=\sum_{d=1}^k\frac1d$, and for $n\ge2^{20}$
we have $\tau_+(M_n)\ge\frac1{25}\binom n2\bigl(\lfloor\frac14\log_2n\rfloor-3\bigr)$. In particular,
$\tau_+(M_n)=\Theta(n^2\log n)$.
\end{proposition}

\begin{proof}
For the lower bound, let $M_n=\sum_kw_k\,u_kv_k^\top$ be a decomposition as above. Since
$u_kv_k^\top\le M_n$, the support of $u_kv_k^\top$ is a positive rectangle $R_k$. At an entry of the
support of $M_n$ every term is at most the entry, so the terms that do not vanish there have total
weight at least $1$. Hence $\mu(\supp M_n)\le\sum_kw_k\,\mu(R_k)\le25\sum_kw_k$ by \cref{thm:cap}.

For the upper bound, root every tree at a vertex $o\in S$. Each component of $T[S]$ that does not
contain $o$ has exactly one vertex whose neighbor $\mathrm{par}_o(j)$ on the path to $o$ lies outside
$S$, and the component of $o$ has none; so $M_n(S,T)$ is the number of $j\in S\setminus\{o\}$ with
$\mathrm{par}_o(j)\notin S$. For an ordered pair $(o,j)$ of distinct vertices and a nonempty set
$D\subseteq[n]\setminus\{o,j\}$, the rows $\{S:o,j\in S,\ S\cap D=\emptyset\}$ and the columns
$\{T:\mathrm{par}_o(j)\in D\}$ form a rectangle on which $M_n\ge1$, so its indicator matrix is a
rank-one matrix dominated by $M_n$; give it the weight $1/(|D|\binom{n-1}{|D|})$. If $o,j\in S$ and
$\mathrm{par}_o(j)\notin S$, the rectangles of $(o,j)$ that contain $(S,T)$ are those with
$D=\{\mathrm{par}_o(j)\}\cup D'$ and $D'\subseteq[n]\setminus(S\cup\{\mathrm{par}_o(j)\})$, and with
$m=n-1-|S|$ and $\frac1{(d+1)\binom{n-1}{d+1}}=\int_0^1s^d(1-s)^{n-2-d}\,ds$ their total weight is
\[
  \sum_{d=0}^m\binom md\frac1{(d+1)\binom{n-1}{d+1}}=\int_0^1(1-s)^{|S|-1}\,ds=\frac1{|S|} .
\]
If $\mathrm{par}_o(j)\in S$, no rectangle of $(o,j)$ contains $(S,T)$. Summing over $o\in S$ and
$j\in S\setminus\{o\}$ gives $|S|\cdot M_n(S,T)/|S|=M_n(S,T)$, so the weighted indicator matrices
sum to $M_n$. The rectangles of one pair $(o,j)$ have total weight
$\sum_{d=1}^{n-2}\binom{n-2}d/\bigl(d\binom{n-1}d\bigr)=\sum_{d=1}^{n-2}\frac{n-1-d}{(n-1)d}\le H_{n-2}$,
and there are $n(n-1)$ pairs.
\end{proof}

The weight of the rectangles of a pair $(o,j)$ is that of a random mask $D$ in which every other
vertex lies independently with probability $s$, averaged over $s$ with the density $(1-s)/s$. The
weights $1/(|D|\binom{n-1}{|D|})$ and the identity in the proof appear in the lower bound of Aprile
and Cslovjecsek on the size of class covers \citep[Theorem~3.26]{Aprile2018thesis}. Kaibel and
Averkov used class covers to cover the support of $M_n$ by $O(n^2\log n)$ rectangles
\citep[Theorem~3.29]{Aprile2018thesis}. Their rectangles consist of the rows that contain two
vertices $u,v$ and avoid a set $D$, and of the trees in which the path between $u$ and $v$ meets
$D$; the rectangles in the proof of \cref{prop:tau} are contained in those with $\{u,v\}=\{o,j\}$.
Since $\tau_+(M)\le\rankp(M)$, an upper bound on $\tau_+$ need not be an upper bound on
nonnegative rank. The difference is particularly pronounced when the row size is fixed.

\begin{proposition}[The self-scaled bound on one layer \leanverified]\label{prop:tau-layer}
For every $2\le s<n$, we have $\tau_+(M_{n,s})\le\mathrm e\,n(n-1)$.
\end{proposition}
\begin{proof}
For each ordered pair $(o,j)$ use the same rectangles as in \cref{prop:tau}, restricted to
$|S|=s$. Set $q=1/s$ and take $D$ by including each vertex of $[n]$ independently with
probability $q$. Discard masks meeting $o$ or $j$ and the empty mask. Give each remaining
rectangle the probability of its mask divided by $sq(1-q)^s$. If $o,j\in S$ and
$\mathrm{par}_o(j)\notin S$, the probability that the mask misses $S$ and contains this
parent is exactly $q(1-q)^s$. Its contribution after normalization is $1/s$. Otherwise the
pair contributes zero. Summing over $o\in S$ and over the vertices $j\in S\setminus\{o\}$ with
$\mathrm{par}_o(j)\notin S$ therefore reconstructs the slack. Each pair costs at most
\[
 \frac{(1-q)^2}{sq(1-q)^s}=\left(1+\frac{1}{s-1}\right)^{s-2}\le\mathrm e.
\]
\end{proof}

Together with \cref{thm:nc-layer}, this separates the nonnegative rank from the self-scaled
bound by a factor $\Omega(n/\log^7n)$ on every row size $n/16\le s\le n/8$. The self-scaled
bound is a fractional quantity: a decomposition may use many rank-one terms with small
weights. The proof of \cref{thm:nc-layer} uses the number of terms, in the union bounds of
\cref{sec:nc-support,sec:nc-tree}.

The remaining question is whether $\xc(P_{\ST}(K_n))=\Theta(n^3)$, or whether
asymmetric formulations can save a factor tending to infinity. \Cref{thm:near-cubic}
rules out every fixed power saving but does not rule out logarithmic savings.
A natural candidate for a cubic lower bound is the restriction of the slack matrix to the
$\binom n3$ triangle inequalities $x(E(S))\le2$, $|S|=3$. For symmetric formulations these rows
already force $\binom n3$ inequalities \citep{Pokutta2026symmetric}, and one may ask whether
every nonnegative factorization of this triangle layer needs $\Omega(n^3)$ terms. Support-based
bounds cannot settle this: the triangle layer is a submatrix of $M_n$, so its rectangle covering
number is $O(n^2\log n)$ by the result of \citet{KhoshkhahTheis2018}. The triangle
layer lies outside the range of \cref{thm:nc-layer}; whether its nonnegative rank is
$\Omega(n^3)$ remains open.

\section{Formalization}\label{sec:formalization}\label{sec:verification}
The Lean~4 formalization \citep{deMouraUllrich2021,mathlib2020} of the near-cubic lower
bound extends the Lemmata entry for the original version of this paper
\citep{PelleritiPokuttaXc2026}. It proves \cref{thm:nc-layer} for the full interval of row
sizes, including arbitrary choices of the anchors, and \cref{thm:near-cubic} both for the
abstract notion of an extension and for real matrix inequalities $Ay\le b$ with equations
$Ey=h$ and affine projection $Py+t$. In the latter statement the target coordinates are
unordered pairs of distinct vertices. The abstract definition includes identically zero
diagonal coordinates; restoring them is linear. The formal proof of the near-cubic bound uses
finite sums for all expectations. In particular, the estimates for selecting the core are
made before restricting to draws with distinct vertices, and the same tree is used when
summing the comparisons. Like the paper, the formal proof of \cref{lem:nc-level} uses the
elementary moment argument rather than the hypercontractivity theorem. Badges on the
intermediate statements refer to their formal counterparts, which may be proved in several
steps rather than as one lemma.

The entry is stated with the notions of the core entry on extended
formulations \citep{PokuttaEFCore2026}: the extension complexity of a set, where an extension may
have any number of auxiliary variables and equations and any affine projection, and the spanning
tree polytope of $K_n$ as the convex hull of the incidence vectors of its spanning trees. For
$n\ge2^{20}$ it proves that every positive rectangle of $M_n$ captures mass less than $25$
(\cref{thm:cap}), and that both the nonnegative rank of the full slack matrix, with subtour and
nonnegativity rows, and the extension complexity of $P_{\ST}(K_n)$ are at least
$\lfloor\frac1{25}\binom n2(\lfloor\frac14\log_2n\rfloor-3)\rfloor$, which gives \cref{cor:covering}
and \cref{thm:main}. It also states the asymptotic form $\xc(P_{\ST}(K_n))\ge\lceil c\,n^2\log
n\rceil$ for an absolute constant $c>0$ and all sufficiently large $n$. The other statements
marked \leanverified{} in \cref{sec:prelim,sec:broom} are lemmas of the formal proof, except
\cref{lem:xc-rank}, which is a result of the core entry described below, and \cref{lem:binomial},
which the entry states as a separate result. \Cref{rem:face-cover} is formalized as the bound of
the rectangle covering number of the support of a slack matrix by the extension complexity, a
result of the core entry that combines \cref{lem:xc-rank} with the rectangle covering bound. The
self-scaled bound and the weighted bound used in the proof of \cref{prop:tau} are also part of the
core entry, and \cref{prop:tau} is part of our entry. All statements depend
only on the standard axioms of Lean.

The entry builds on two other entries of the repository. The full slack matrix of the spanning
tree polytope, the subtour slacks and the spanning trees of $K_n$ are those of the entry on the
nonnegative rank of this slack matrix \citep{PokuttaMinSplit2026}. The extension complexity, the
spanning tree polytope, nonnegative factorizations, and the lower bound of the extension complexity
of a polytope by the nonnegative rank of any slack matrix of valid inequalities are those of the
core entry \citep{PokuttaEFCore2026}; the latter is \cref{lem:xc-rank}. Harris' inequality is
derived from the FKG inequality of Mathlib, for the product measures used here.

For the double-broom bound the formal proof differs from the one given here in three
technical points. Every estimate is proved
in a counting form at a fixed large ground, with finite sums over the product sample space instead
of conditional probabilities; for example, the mass of the captures with a regular second hub $b$
and large ground $X$ is at most $6p'e(1-p')^{e-1}\,2^{-(n-3)}/(n(n-1)(n-2))$, and the sum over the
levels and over the $n2^{n-1}$ pairs $(X,b)$ gives the bound of \cref{prop:regular} directly,
without \cref{lem:binomial}. The links of all second hubs are realized on one common product cube,
in which the vertices outside the allowed set of a hub are ignored; this replaces the projection
in the proof of \cref{lem:links}. Finally, \cref{lem:cross} is proved by induction on the ground set
instead of the spectral argument.

\section*{AI use statement}
Generative AI was used extensively in this work. The original lower bound argument, including the
double-broom witness and the cap on positive rectangles, was collaboratively developed by AI agents working in a shared workspace under the direction of and in interaction with the authors; the agents included Claude Opus 5.5
(Anthropic) and GPT-6.2 Astra (OpenAI). The Lean
formalization was developed by AI agents and replayed independently by a further agent.
The first version of the manuscript was drafted with the help of Claude Opus 5.5
from the audited arguments and the formalization, and the authors edited and reviewed its
mathematical arguments and formal statements. The same AI-assisted workflow was used for the
near-cubic lower bound, its formalization and this revision, including separate reviews of the
arguments by AI agents. The authors take responsibility for the final content, including
material developed with the aid of generative AI.

\section*{Acknowledgments}
This research was conducted in the context of the Agentic AI in Mathematics (EF-LiOpt-3) project
at the Berlin Mathematics Research Center MATH$^+$ (EXC-2046/2, project ID 390685689), funded by
the Deutsche Forschungsgemeinschaft (DFG, German Research Foundation) under Germany's Excellence
Strategy. This work has been partially supported by OpenAI's Academic Researchers program.

\appendix
\section{Consequences for sparse graphs}\label{app:sparse}
For a finite simple connected graph $G$, let $P_{\ST}(G)$ be the convex hull of the edge-incidence
vectors of its spanning trees. The complete-graph lower bound transfers to $G$ through clique minors.

\begin{lemma}[Minor transfer \leanverified]\label{lem:minor-transfer}
If $G$ and $H$ are finite simple connected graphs and $H$ is a minor of $G$, then $P_{\ST}(H)$ is
affinely isomorphic to a face of $P_{\ST}(G)$. In particular,
$\xc(P_{\ST}(H))\le\xc(P_{\ST}(G))$.
\end{lemma}

\begin{proof}
Take disjoint connected branch sets for $H$ in $G$. While some vertex is uncovered, use an edge
from a covered vertex to an uncovered one to add the latter to the branch set at the covered end.
Connectivity of $G$ ensures that this extends the branch sets to a partition of $V(G)$.
Fix a spanning tree in each branch set and let $F$ be the union of their edge sets. For each
edge of $H$ choose one representative edge of $G$ between its branch sets, forming a set $R$.
In $P_{\ST}(G)$ impose
\[
  x_e=1 \quad(e\in F),\qquad x_e=0 \quad(e\in E(G)\setminus(F\cup R)).
\]
Since $0\le x_e\le1$ throughout $P_{\ST}(G)$, these equations cut out the face generated by the
tree vectors that satisfy them. Every spanning tree of $H$ lifts by adding its representatives
to $F$, giving a connected graph on $V(G)$ with $\lvert V(G)\rvert-1$ edges. Conversely,
contracting $F$ in a tree on this face gives a spanning tree of $H$. Projection onto the
representative coordinates is therefore an affine isomorphism: its inverse restores the fixed
coordinates. Pulling back the fixing equations along an extension's projection adds no
inequalities.
\end{proof}

\begin{corollary}[Clique minors \leanverified]\label{cor:nc-minor}
If a connected $N$-vertex graph $G$ contains a $K_t$ minor with $\ln t\ge10^4$, then
\[
 \xc(P_{\ST}(G))>\frac{t^3}{10^{90}(\ln t)^7}.
\]
For every fixed $b>0$, if $t\ge b\sqrt N$ and $N$ is sufficiently large, then
$\xc(P_{\ST}(G))>b^3N^{3/2}/(10^{90}(\ln N)^7)$.
\end{corollary}
\begin{proof}
Apply \cref{lem:minor-transfer,thm:near-cubic}. For the second claim, take
$N\ge(e^{10^4}/b)^2$ and use $b\sqrt N\le t\le N$.
\end{proof}
The explicit double-broom bound of \cref{thm:main} with $n=t$ also applies for $t\ge2^{20}$.

\paragraph{Random regular graphs and subdivided cliques.}
For each fixed $d\ge3$, a uniformly random simple labelled $d$-regular graph on $N$ vertices
is connected \citep{Wormald1981connectivity} and has a clique minor of order $\Omega(\sqrt N)$
\citep[Theorem~1]{FountoulakisKuhnOsthus2009} with probability tending to one as $N\to\infty$
through $dN$ even. Its spanning tree polytope thus has extension complexity
$\Omega(N^{3/2}/(\ln N)^7)$
with high probability, including for $d=3$. Subdividing each edge of $K_k$ once gives a graph
on $N=k+\binom{k}{2}$ vertices with a $K_k$ minor, obtained by contracting one half of each
subdivided edge. This gives the same lower bound. \citet[Section~5]{AprileFioriniHuynhJoretWood2021}
singled out random cubic graphs and once-subdivided cliques as test cases.

\paragraph{A subcubic class with small separators.}
For $k\ge1$, form $X_k$ on two layers of a $k\times k$ array. Put path edges along the rows of
the first layer and the columns of the second, and join the two copies of each cell by a rung.
This gives $N=2k^2$ vertices of degree at most three. For branch set $i$, take row $i$ in the
first layer and column $i$ in the second, joined by the diagonal rung. For $i\ne j$, the rung
at $(i,j)$ joins branch sets $i$ and $j$, yielding a $K_k$ minor. This is the row-and-column
construction for the double grid \citep[Section~3]{Wood2011cliqueminors} with the other grid
edges omitted. Hence $\xc(P_{\ST}(X_k))=\Omega(N^{3/2}/(\ln N)^7)$.

Every $m$-vertex subgraph of $X_k$, for $m\ge1$, has a half-balanced separator of size at most
$3\sqrt m$, that is, a set of at most $3\sqrt m$ vertices whose removal leaves no component with
more than $m/2$ vertices. Set $L=\lceil\sqrt m\rceil$ and remove a row residue class modulo $L$
containing at
most $m/L$ vertices. The surviving strips have at most $L-1$ rows and no edges between them.
If vertices remain, order them strip by strip and by column within each strip. Remove the
column slice containing a median vertex, within its strip, at cost at most $2(L-1)$ vertices.
The vertices before and after the slice each number at most $m/2$ and have no edges between them:
no edge crosses between strips or skips the deleted column. The total cost is at most
$m/L+2(L-1)\le3\sqrt m$.

The class of all subgraphs of the $X_k$ also has bounded density and polynomial expansion.
Every edge changes each grid coordinate by at most one, so a radius-$r$ branch set lies above
at most $(2r+1)^2$ cells and has at most $6(2r+1)^2$ outgoing edges. Hence every $r$-shallow
minor has maximum degree at most $6(2r+1)^2$, a bound that is polynomial in $r$ and independent of
$k$. Thus a single class gives negative answers to all four questions of
\citet[Section~5]{AprileFioriniHuynhJoretWood2021} about linear-size formulations under strongly
sublinear separators, bounded expansion, bounded maximum degree, or bounded density. This does
not refute their Conjecture~14 for proper minor-closed classes, since the $X_k$ have clique minors
of unbounded order.

The formalization extends the minor transfer in \citet{PelleritiPokuttaXc2026} to
\cref{cor:nc-minor} and the explicit bounds for once-subdivided cliques and the graphs $X_k$.
The random-graph inputs and the separator and expansion arguments are not part of this
formalization.

\bibliographystyle{plainnat}

\end{document}